\pdfoutput=1
\documentclass[12pt,reqno]{amsart}
\usepackage[a4paper,margin=26mm]{geometry}
\usepackage[T1]{fontenc}
\usepackage{lmodern}
\usepackage{amsmath,amssymb,amsthm,mathtools}
\usepackage{microtype,needspace}
\usepackage{graphicx,tikz}
\usepackage[caption=false,labelfont=up,font=footnotesize]{subfig}
\usepackage{capt-of}
\usepackage[numbers,sort&compress]{natbib}
\usepackage[colorlinks=true,linkcolor=blue,citecolor=blue,urlcolor=blue]{hyperref}
\numberwithin{equation}{section}
\newtheorem{theorem}{Theorem}[section]
\newtheorem{proposition}[theorem]{Proposition}
\newtheorem{lemma}[theorem]{Lemma}
\theoremstyle{remark}
\newtheorem{remark}[theorem]{Remark}
\usepackage[normalem]{ulem}
\mathtoolsset{showonlyrefs}
\usepackage{soul}

\allowdisplaybreaks[2]
\newcommand{\Lp}[1]{L_{#1}(\phi,\ldots,\phi)}
\newcommand{\LRp}[1]{L^R_{#1}(\phi,\ldots,\phi)}

\title{Analysis of the Reduced Inverse Born Series}
\author{Manabu Machida}
\address{Department of Informatics, Faculty of Engineering, Kindai University, Higashi-Hiroshima 739-2116, Japan}
\email{}
\author{John C. Schotland}
\address{Department of Mathematics and Department of Physics, Yale University, New Haven, CT, USA}
\email{john.schotland@yale.edu}
\author{Jenn-Nan Wang}
\address{Institute of Applied Mathematical Sciences, National Taiwan University, Taipei 106, Taiwan}
\email{jnwang@math.ntu.edu.tw}
\date{}
\hypersetup{
pdftitle={Analysis of the reduced inverse Born series},
pdfauthor={John C. Schotland and Jenn-Nan Wang}}

\begin{document}
\maketitle

\begin{abstract}
 The reduced inverse Born series (RIBS) is a subseries of the inverse Born series (IBS). We analyze the convergence and approximation error of the RIBS and characterize the conditions under which cancellations in the IBS lead to the RIBS. Our results are illustrated by numerical simulations, which indicate that under practical conditions, the RIBS is considerably more advantageous than the IBS for large scale problems.
\end{abstract}


\section{Introduction}
\label{sec:main}

The inverse Born series (IBS) is a reconstruction method that has been applied to a wide range of inverse problems. These include those of optical tomography \cite{MarkelOSullivanSchotland2003,MoskowSchotland2008,MoskowSchotland2009,PanasyukEtAl2006,MachidaSchotland2015}, electrical impedance tomography \cite{ArridgeMoskowSchotland2012,AbhishekBonnetMoskow2020,GardeHyvonen2022,GardeHyvonenKuutela2023} and acoustic imaging \cite{WegleinEtAl2003,KilgoreMoskowSchotland2012,CakoniMengZhou2025}, among others \cite{KilgoreMoskowSchotland2017,BardsleyGuevaraVasquez2014}. The convergence and stability of the IBS have been analyzed in \cite{MoskowSchotland2008,HoskinsSchotland2022} and further discussed in \cite{MahankaliYang2023}. Related approaches to nonlinear inversion are discussed in \cite{Louis1996,Snieder1998}. The IBS has its origins in quantum mechanical inverse scattering theory \cite{JostKohn1952,Moses1956,Prosser1969,DevaneyWolf1982}. See {\cite{MoskowSchotland2019}} for a review of the method and its applications.

The principal computational advantage of the IBS, in comparison to optimization-based methods, is that {a numerical PDE solver for the forward problem is generally not required}.  The reduced inverse Born series (RIBS) {\cite{MarkelSchotland2022}} is a subseries of the IBS that exhibits certain approximate cancellation properties. More precisely, at $j$th order the IBS contains  $2^{j-1} - 1$ terms. In contrast, the RIBS has only one term per order, making it considerably more practical for large scale problems.  In this paper, we analyze the convergence and error of the RIBS and characterize its performance with numerical simulations.

We begin by recalling the essential facts about the IBS. Let $X$ and $Y$ be Banach spaces and introduce the multilinear operators $K_j : X^j \to Y$, where $X^j$ denotes the $j$-fold Cartesian product of $X$. The norm of a bounded $j$-linear operator $M:X^j\to Y$ is defined as
$$\|M\|=\sup\{\|M(u_1,\ldots,u_j)\|_Y:\|u_1\|_X,\ldots,\|u_j\|_X\leq1\}.$$
 We consider the series
\begin{equation}
 \phi=K_1\eta+K_2(\eta,\eta)+K_3(\eta,\eta,\eta)+\cdots,
 \label{eq:forward}
\end{equation}
where $\eta\in X$ and $\phi\in Y$. We assume throughout that $K_j$ is a bounded operator with
\begin{equation}
 \|K_j \|\leq\nu\mu^{j-1},
 \label{eq:born-bound}
\end{equation}
for {positive} constants $\mu$ and $\nu$. We will refer to $K_j $ as forward operators and \eqref{eq:forward} as the Born series. {The series} \eqref{eq:forward} defines the forward map $\eta \mapsto \phi$. We note that the Born series converges in norm provided that $\|\eta\|_X < 1/\mu$.

The inverse problem is to determine $\eta$ from measurements of $\phi$. Accordingly, we seek a map $ \phi\mapsto\eta$  defined by the series
\begin{equation}
 \widetilde\eta=L_1\phi+L_2(\phi,\phi)
                    +L_3(\phi,\phi,\phi)+\cdots ,
 \label{eq:ibs-sum}
\end{equation}
where $L_1:Y\to X$ is a bounded linear operator and the inverse operators $L_j:Y^j\to X$ is a bounded $j$-linear operator. We will refer to \eqref{eq:ibs-sum} as the IBS.
The inverse operators  are determined by substituting \eqref{eq:ibs-sum} into \eqref{eq:forward} and collecting terms with the same power of $\phi$ \cite{HoskinsSchotland2022}. We thus obtain 
\begin{equation}
 L_j(\phi,\ldots,\phi)
 =-\sum_{n=2}^{j}
 \sum_{\substack{i_1+\cdots+i_n=j}}
 L_1K_n\bigl(L_{i_1}(\phi,\ldots,\phi),\ldots,
 L_{i_n}(\phi,\ldots,\phi)\bigr),
 \quad j\geq2 . \label{eq:ibs-rec}
\end{equation}
 We note that the operator $K_1$ generally does not have a bounded inverse. We then take $L_1$ to be a bounded regularized inverse of $K_1$ and retain \eqref{eq:ibs-rec} as the definition of the operators $L_j$. All nonlinear corrections are thus computed from the forward operators and the  linear operator $L_1$. 
 
 \begin{remark}
As explained in Section \ref{sec:scattering}, evaluation of the forward operators requires knowledge of the Green's function in a homogeneous medium, which can generally be determined without the use of a numerical PDE solver.
 \end{remark}

The convergence and error of the IBS can be characterized as follows \cite{HoskinsSchotland2022}. {There exists an $R$ such that if $\|L_1\phi\|_X<R$, then the IBS converges and
\begin{equation*}
\left\|\eta-\sum_{{j}=1}^N L_{{j}}(\phi,\ldots, \phi)
\right\|_X
\le
C\|
(I-{L_1}K_1)\eta
\|_X
+ C'
\left(\frac{\|L_1\phi\|_X}{R}\right)^{N+1}
\frac{1}{1-\frac{\|L_1\phi\|_X}{R}} ,
\end{equation*}
where $C, C'$ are independent of $N$ and $\phi$.

The operators $L_j$ have a recursive structure, from which it follows that at each order {$j\geq2$}, the IBS contains  $2^{j-1} - 1$ {terms}. It was observed in \cite{MarkelSchotland2022} that these {terms} approximately cancel in pairs, such that one {term} remains at each order. Following
\cite{MarkelSchotland2022}, the RIBS is defined by
\begin{equation}
 \eta_R= L_1^R{(\phi)}+L_2^R(\phi,\phi)
                    +L_3^R(\phi,\phi,\phi)+\cdots ,
\label{eq:ribs-sums}
\end{equation}
where
\begin{align}
 L_1^R(\phi)&=L_1\phi,\nonumber\\
 L_j^R(\phi,\ldots,\phi)
 &=-L_1K_2\bigl(L_{j-1}^R(\phi,\ldots,\phi),L_1\phi\bigr),
 \quad j\geq2.
 \label{eq:ribs-rec}
\end{align}
When the cancellation identities of Section~\ref{sec:cancellation}
hold, the coefficients of the RIBS coincide with those of the IBS. Otherwise,
the RIBS is an approximation to the IBS. The purpose of this paper is to analyze
the accuracy of this approximation, which is the content of the following theorems.

We write $$\eta_{R,N}=\sum_{j=1}^{N}L_j^R(\phi,\ldots,\phi)$$ for the $N$th partial sum of the RIBS and set
\begin{align}
 \theta=\mu\nu\|L_1\|\,\|L_1\phi\|_X.
 \label{eq:theta}
\end{align}

\begin{theorem}[Convergence of the RIBS]
\label{thm:ribs}
If
\begin{equation}
 \|L_1\phi\|_X<\frac{1}{\mu\nu\|L_1\|},
 \label{eq:reduced-condition}
\end{equation}
{that is, $\theta<1$,} then the RIBS converges.
Moreover, its sum is given by
\begin{equation}
 \eta_R=(I+A)^{-1}L_1\phi,
 \label{eq:resolvent}
\end{equation}
where the operator $A$ is defined by
\begin{equation}
A u=L_1K_2(u,L_1\phi) {,}
 \label{eq:T}
\end{equation}
{and for $N\geq1$,
\begin{equation}
 \|\eta_R-\eta_{R,N}\|_X\leq\frac{\|L_1\phi\|_X\,\theta^N}{1-\theta}.
 \label{eq:tail}
\end{equation}}
\end{theorem}

\begin{theorem}[Reconstruction error of the RIBS]
\label{thm:absolute}
Suppose  that 
\begin{equation}
\|L_1\phi\|_X\leq\frac{1}{4\mu\nu\|L_1\|}
 \label{eq:quarter-condition}
\end{equation}
and 
\begin{equation}
 \mu\|\eta\|_X<
 1-\sqrt{\frac{\nu\|L_1\|}{1+\nu\|L_1\|}}.
 \label{eq:ribs-error-condition}
\end{equation}
Then, {for every $N\geq1$,}
\begin{align}
 \left\|\eta-\sum_{j=1}^{N}L_j^R(\phi,\ldots,\phi)\right\|_X
 \leq{}&{\frac43(1+\nu\|L_1\|)\|(I-L_1K_1)\eta\|_X}
 \nonumber\\
 &+{\frac43\mu^2\sqrt{\nu\|L_1\|}
       (1+\nu\|L_1\|)^{3/2}\|\eta\|_X^3}
 \nonumber\\
 &+{\frac43\|L_1\phi\|_X\,\theta^N} {.}
 \label{eq:absolute}
\end{align}
The same estimate without the last term holds for $\|\eta-\eta_R\|_X$.
\end{theorem}

We note that the hypotheses for Theorems \ref{thm:ribs} and \ref{thm:absolute} are different. The condition
\eqref{eq:quarter-condition} restricts the transformed data to a
quarter of the radius in Theorem~\ref{thm:ribs}, and
\eqref{eq:ribs-error-condition} also guarantees convergence of the
forward Born series. Section~\ref{sec:proofs} proves the more
general estimate \eqref{eq:absolute-general}, which requires only
\eqref{eq:born-bound}, \eqref{eq:reduced-condition} and
$\mu\|\eta\|_X<1$, with constants depending on $\theta$.

The following result compares the limits of the RIBS and IBS.

\begin{theorem}[Comparison of IBS and RIBS]
\label{thm:comparison}
Suppose that $\theta < 1$ and that
$\mu\sum_{j=1}^{\infty}\|L_j(\phi,\ldots,\phi)\|_X <1$.
Then the IBS and the RIBS converge and their sums
$\widetilde\eta$ and $\eta_R$ satisfy
\begin{equation}
\begin{split}
 \|\widetilde\eta-\eta_R\|_X
 &\leq
 \frac{\mu^2\nu\|L_1\|(1+\nu\|L_1\|)\|\widetilde\eta\|_X^3}
 {(1-\theta)\bigl(1-\mu\|\widetilde\eta\|_X\bigr)}\\
\end{split}
 \label{eq:comparison}
\end{equation}
\end{theorem}

The above results are tested by means of numerical simulations. In
particular, we consider the recovery of smooth and discontinuous
coefficients of the two-dimensional Helmholtz equation from the
scattering amplitude. For these data, the
difference between the sums of the IBS and the RIBS is of cubic order
in the contrast, as predicted by Theorem~\ref{thm:comparison}. At low contrast it agrees with the cubic term to
within one percent. The RIBS converges in a few
terms, the nonlinear terms remove most of the linearization error,
and the remaining error is comparable to the regularization error
$(I-L_1K_1)\eta$. At higher contrast, the error due to the reduction
can exceed the regularization error. The above estimates are conservative. Beyond the radius of
convergence, $(I+A)^{-1}L_1\phi$ can still be computed by an
iterative solver, and it remains more accurate than the linear
reconstruction $L_1\phi$ over a range of contrasts. Finally, with noise
of a few percent in the data, the reconstructions are relatively stable.

This paper is organized as follows. Section \ref{sec:proofs} contains the proofs of the above theorems. The mechanism behind the cancellations {is} discussed in Section \ref{sec:cancellation}. An application to inverse scattering is presented in Section \ref{sec:scattering}. Sections \ref{sec:algorithms} and \ref{sec:numerics} are devoted to numerical simulations. Two appendices discuss technical details.

\section{Proofs of the main results}
\label{sec:proofs}
\subsection{Convergence of the RIBS}
Recall the definition \eqref{eq:T} of the operator $A$.
It follows from \eqref{eq:ribs-rec}, by induction on $j$, that
\begin{equation}
 L_j^R(\phi,\ldots,\phi)=(-A)^{j-1}L_1\phi ,
 \quad j\geq1{.}
 \label{eq:reduced-term}
\end{equation}
Thus the RIBS is a Neumann series.
\begin{proof}[Proof of Theorem~\ref{thm:ribs}]
First we estimate $\|A\|$ as follows:
\begin{equation}
\|A\| \le \|L_1\| \|K_2\| \|L_1\phi\|_X
\le \theta {,}
\label{eq:A-bound}
\end{equation}
where we have used \eqref{eq:born-bound} and the fact that by \eqref{eq:reduced-condition}, $\theta<1$.
It follows that
\begin{equation*}
{\sum_{j=1}^{\infty}\|L_j^R(\phi,\ldots,\phi)\|_X}
\le \sum_{{j=1}}^{{\infty}} \|A\|^{j-1} \|L_1\phi\|_X  \le \frac{1}{1-\theta} \|L_1\phi\|_X  ,
\end{equation*}
which is finite. Thus the RIBS converges and $\|\eta_R\|_X\leq\|L_1\phi\|_X/(1-\theta)$.

Similarly, the Neumann series $\sum_{n\geq0}(-A)^n$ converges in operator norm, since $\|(-A)^n\|\leq\theta^n$. Its sum is $(I+A)^{-1}$ and
\begin{equation}
 \|(I+A)^{-1}\|
 \leq\frac{1}{1-\theta}.
 \label{eq:resolvent-bound}
\end{equation}
Eq.~\eqref{eq:resolvent} follows by {expanding $(1+A)^{-1}$}, applying this series to $L_1\phi$ and using \eqref{eq:reduced-term}. Finally, by \eqref{eq:reduced-term},
\begin{equation*}
 \eta_R-\eta_{R,N}=\sum_{j=N+1}^{\infty}(-A)^{j-1}L_1\phi=(-A)^N\eta_R,
\end{equation*}
so that $\|\eta_R-\eta_{R,N}\|_X\leq\theta^N\|\eta_R\|_X$, which gives \eqref{eq:tail}.
\end{proof}

\subsection{Reconstruction error}
The idea of the proof of Theorem~\ref{thm:absolute} is to compare $\eta$ with $\eta_R$
by applying $I+A$ to their difference. Since $(I+A)\eta_R=L_1\phi$, we
need only compute $(I+A)\eta$. To do so, we apply $L_1$ to the forward
series, which expresses $L_1\phi$ in terms of $\eta$, and substitute
the result into $L_1\phi$ and into $A\eta=L_1K_2(\eta,L_1\phi)$. This
leads to the identity \eqref{eq:absolute-identity}, whose right-hand
side has three terms. The first two depend only on the regularization
error $(I-L_1K_1)\eta$. The third is  $\mathcal D(\eta)$,
which collects the differences between the terms $L_1K_m$ of the
transformed forward series and the compositions
$L_1K_2\bigl(\cdot,L_1K_{m-1}\bigr)$ generated by the reduced
recurrence. These differences begin at third order, and
Lemma~\ref{lem:defect} bounds $\mathcal D(\eta)$ by a multiple of
$\|\eta\|_X^3$. Inverting $I+A$, whose inverse has norm at most
$1/(1-\theta)$, then gives the error estimate.

It will prove useful to define the operators
\begin{align}
 \mathcal D_m(u_1,\ldots,u_m)
 &={}L_1K_2\bigl(u_1,L_1K_{m-1}(u_2,\ldots,u_m)\bigr)
 \nonumber\\
 & \quad -L_1K_m(u_1,\ldots,u_m), \quad m\ge 3 ,
  \label{eq:degree-defect}\\
 \mathcal D(u)&=\sum_{m=3}^{\infty}\mathcal D_m(u,\ldots,u).
 \label{eq:defect}
\end{align}
The following estimate is used in the proofs of both the
reconstruction and the comparison bounds.

\begin{lemma}
\label{lem:defect}
The series \eqref{eq:defect}
converges  for $\mu\|u\|_X<1$, and
\begin{equation}
 \|\mathcal D(u)\|_X
 \leq
 \frac{\mu^2\nu\|L_1\|(1+\nu\|L_1\|)\|u\|_X^3}
 {1-\mu\|u\|_X}.
 \label{eq:defect-bound}
\end{equation}
\end{lemma}

\begin{proof}
The norm of \eqref{eq:degree-defect} satisfies
\begin{align}
 \|\mathcal D_m\|
 &\leq\|L_1\|^2\|K_2\|\|K_{m-1}\|
       +\|L_1\|\|K_m\|
 \nonumber\\
 &\leq\nu\|L_1\|(1+\nu\|L_1\|)\mu^{m-1}.
 \label{eq:degree-defect-bound}
\end{align}
It follows that
\begin{equation*}
 \sum_{m=3}^{\infty}\|\mathcal D_m(u,\ldots,u)\|_X
 \leq\nu\|L_1\|(1+\nu\|L_1\|)
       \sum_{m=3}^{\infty}\mu^{m-1}\|u\|_X^m.
\end{equation*}
Summing the geometric series proves the assertion.
\end{proof}

\begin{proof}[Proof of Theorem~\ref{thm:absolute}]
First we note that by \eqref{eq:ribs-error-condition}, $\mu\|\eta\|_X<1$, thus the forward series \eqref{eq:forward} converges. Applying $L_1$ to \eqref{eq:forward} gives
\begin{equation}
 L_1\phi=L_1K_1\eta+
 \sum_{m=2}^{\infty}L_1K_m(\eta,\ldots,\eta).
 \label{eq:transformed-forward}
\end{equation}

Next we prove the identity
\begin{equation}
 (I+A)(\eta-\eta_R)=(I-L_1K_1)\eta-L_1K_2\bigl(\eta,(I-L_1K_1)\eta\bigr)
 +\mathcal D(\eta).
 \label{eq:absolute-identity}
\end{equation}
We proceed by using the linearity of $I+A$ and the definition of
$A$ and \eqref{eq:resolvent}:
\begin{equation}
 (I+A)(\eta-\eta_R)=\eta+A\eta-(I+A)\eta_R
 =\eta+L_1K_2(\eta,L_1\phi)-L_1\phi .
 \label{eq:identity-start}
\end{equation}
Insert \eqref{eq:transformed-forward} into the
second argument of $K_2$, which is bounded and linear in that argument. We then have
\begin{equation}
 L_1K_2(\eta,L_1\phi)=L_1K_2(\eta,L_1K_1\eta)+\underbrace{\sum_{m=2}^{\infty}
 L_1K_2\bigl(\eta,L_1K_m(\eta,{\ldots},\eta)\bigr)}_{=:S_1}.
 \label{eq:identity-S1}
\end{equation}
By \eqref{eq:born-bound}, the norm of the summand of $S_1$ satisfies
\[
 \bigl\|L_1K_2\bigl(\eta,L_1K_m({\eta,\ldots,\eta})\bigr)\bigr\|_X
 \leq \nu^2\|L_1\|^2\mu^m\|\eta\|_X^{m+1},
\]
and thus $S_1$ converges since $\mu \| \eta\|_X < 1$.
By \eqref{eq:transformed-forward},
\begin{equation}
 L_1\phi=L_1K_1\eta+L_1K_2(\eta,\eta)
 +\underbrace{\sum_{m=3}^{\infty}L_1K_m({\eta,\ldots,\eta})}_{=:S_2}.
 \label{eq:identity-S2}
\end{equation}
Inserting \eqref{eq:identity-S1} and \eqref{eq:identity-S2} into
\eqref{eq:identity-start} we obtain
\begin{align*}
 (I+A)(\eta-\eta_R)
 ={\bigl(}\eta-L_1K_1\eta\bigr)
 +\bigl(L_1K_2(\eta,L_1K_1\eta)-L_1K_2(\eta,\eta)\bigr)
 +\bigl(S_1-S_2\bigr) .
\end{align*}
Since $K_2$ is linear in its second argument, the second term equals $L_1K_2(\eta,L_1K_1\eta-\eta)=-L_1K_2\bigl(\eta,(I-L_1K_1)\eta\bigr)$. In the third term, combine the two convergent series termwise. By \eqref{eq:degree-defect} and \eqref{eq:defect},
\begin{equation*}
 S_1-S_2=\sum_{m=3}^{\infty}\Bigl[L_1K_2\bigl(\eta,L_1K_{m-1}(\eta,\ldots,\eta)\bigr)
 -L_1K_m(\eta,\ldots,\eta)\Bigr]=\mathcal D(\eta),
\end{equation*}
which converges by Lemma~\ref{lem:defect}. 
This
proves \eqref{eq:absolute-identity}.

We now use \eqref{eq:absolute-identity} to prove the error estimate.
Apply $(I+A)^{-1}$ to \eqref{eq:absolute-identity} to obtain
\[
 \eta-\eta_R=(I+A)^{-1}\Bigl[(I-L_1K_1)\eta-L_1K_2\bigl(\eta,(I-L_1K_1)\eta\bigr)
 +\mathcal D(\eta)\Bigr].
\]
{By \eqref{eq:born-bound},}
\begin{align*}
 \bigl\|L_1K_2\bigl(\eta,(I-L_1K_1)\eta\bigr)\bigr\|_X
 &\leq\|L_1\|\,\|K_2\|\,\|\eta\|_X\,\|(I-L_1K_1)\eta\|_X\\
 &\leq{\mu\nu}\|L_1\|\|\eta\|_X\,\|(I-L_1K_1)\eta\|_X \\
 \end{align*}
Using \eqref{eq:resolvent-bound}, the triangle inequality and Lemma~\ref{lem:defect} we obtain
\begin{align}
 \|\eta-\eta_R\|_X
 &\leq\frac{1}{1-\theta}\Bigl(\|(I-L_1K_1)\eta\|_X
 +\mu\nu\|L_1\|\,\|\eta\|_X\,\|(I-L_1K_1)\eta\|_X+\|\mathcal D(\eta)\|_X\Bigr)
 \nonumber\\
 &\leq\frac{1+\mu\nu\|L_1\|\,\|\eta\|_X}{1-\theta}\,\|(I-L_1K_1)\eta\|_X
 +\frac{\nu\|L_1\|\,(1+\nu\|L_1\|)\,\mu^2\|\eta\|_X^3}{(1-\theta)(1-\mu\|\eta\|_X)} ,
 \label{eq:absolute-general}
\end{align}
since $\theta<1$ and $\mu\|\eta\|_X<1$.

{Condition \eqref{eq:quarter-condition} implies $\theta\le 1/4$ and thus $1/(1-\theta)\le 4/3$. Therefore,}
\[
 \frac{1+\mu\nu\|L_1\|\,\|\eta\|_X}{1-\theta}
{\le\frac 43 (1+\nu\|L_1\|)}
\]
{and by \eqref{eq:ribs-error-condition}}
\[
 \frac{1}{(1-\theta)(1-\mu\|\eta\|_X)} \leq{\frac43}\sqrt{\frac{1+\nu\|L_1\|}{\nu\|L_1\|}} .
\]
This gives
\begin{align*}
 \frac{\nu\|L_1\|\,(1+\nu\|L_1\|)\,\mu^2\|\eta\|_X^3}{(1-\theta)(1-\mu\|\eta\|_X)} \le
 {\frac43}\,\mu^2\sqrt{\nu\|L_1\|}\,(1+\nu\|L_1\|)^{3/2}\|\eta\|_X^3 .
\end{align*}
Putting everything together, we have
\begin{equation} \label{eq:infinite}
{\begin{aligned}
 \|\eta-\eta_R\|_X&\leq \frac 43({1+\nu\|L_1\|})\|(I-L_1K_1)\eta\|_X\\
 &+\frac43\mu^2\sqrt{\nu\|L_1\|}\,(1+\nu\|L_1\|)^{3/2}\|\eta\|_X^3 .
 \end{aligned}}
\end{equation}
{Since $\eta-\eta_{R,N}=(\eta-\eta_R)+(\eta_R-\eta_{R,N})$, the} triangle inequality, \eqref{eq:infinite}, \eqref{eq:tail}  {give} \eqref{eq:absolute}{.}
\end{proof}

\subsection{Comparison of IBS and RIBS}
{\label{sec:comparison-proof}}
The idea of the proof of Theorem~\ref{thm:comparison} follows the same strategy as in Theorem~\ref{thm:absolute}, namely
$\eta$ is replaced by the sum $\widetilde\eta$ of the IBS. The identity \eqref{eq:coefficient-cancellation} of
Section~\ref{sec:cancellation} shows that the coefficients of the IBS
satisfy the reduced recurrence up to a finite sum of the
$\mathcal D_m$ evaluated at lower-order coefficients of the IBS.
Summing over all orders gives an expression for
$(I+A)(\widetilde\eta-\eta_R)$ as a sum of such terms. The
condition $\mu S<1$ ensures that this sum converges absolutely, thus it
can be rearranged, and the rearranged sum is $\mathcal D(\widetilde\eta)$.
The estimate then follows from Lemma~\ref{lem:defect} and the bound on
$(I+A)^{-1}$, as before. Thus the difference between the IBS and the
RIBS is controlled by the same error that appears in the error of the
RIBS, evaluated at $\widetilde\eta$ instead of $\eta$.

\begin{lemma}
\label{lem:finite-identity}
For every $j\geq2$,
\begin{equation}
 \Lp{j}+A\Lp{j-1}=E_j,
 \label{eq:finite-identity}
\end{equation}
where
\begin{equation*}
 E_j=\sum_{m=3}^{j}
 \sum_{\substack{i_1+\cdots+i_m=j}}
 \mathcal D_m\bigl(\Lp{i_1},\ldots,\Lp{i_m}\bigr),
\end{equation*}
and $E_2=0$.
\end{lemma}

\begin{proof}
We split the right-hand side of \eqref{eq:ibs-rec} into three parts.
\begin{enumerate}
\item 
The term with $n=2$ and $(i_1,i_2)=(j-1,1)$, which is
 \begin{equation*}
 -L_1K_2\bigl(\Lp{j-1},L_1\phi\bigr)=-A\Lp{j-1}.
 \end{equation*}
\item The terms with $n=2$ and $i_2\geq2$. These occur only when
 $j\geq3$. For each such term, \eqref{eq:ibs-rec} with $j=i_2$ gives
 \begin{align*}
 &-L_1K_2\bigl(\Lp{i_1},\Lp{i_2}\bigr)\\
 &\quad=\sum_{n'=2}^{i_2}
 \sum_{\substack{k_1+\cdots+k_{n'}=i_2\\k_1,\ldots,k_{n'}\geq1}}
 L_1K_2\Bigl(\Lp{i_1},
 L_1K_{n'}\bigl(\Lp{k_1},\ldots,\Lp{k_{n'}}\bigr)\Bigr).
 \end{align*}
 Put $m=n'+1$. Since $i_1\geq1$, $i_2\geq2$ with $i_1+i_2=j$, $n'$ and
 $(k_1,\ldots,k_{n'})$ vary, the tuple
 $(i_1,k_1,\ldots,k_{m-1})$ runs exactly once through the
 compositions of $j$ into $m$ positive parts, for $3\leq m\leq j$.
 Indeed, given such a composition, $i_2=k_1+\cdots+k_{m-1}\geq m-1\geq2$
 and $n'=m-1\leq i_2$ are determined by it. Relabelling
 $(k_1,\ldots,k_{m-1})$ as $(i_2,\ldots,i_m)$, these terms add up to
 \begin{equation*}
 \sum_{m=3}^{j}
 \sum_{\substack{i_1+\cdots+i_m=j}}
 L_1K_2\Bigl(\Lp{i_1},
 L_1K_{m-1}\bigl(\Lp{i_2},\ldots,\Lp{i_m}\bigr)\Bigr).
 \end{equation*}
\item The terms with $n=m\geq3$, which are
 \begin{equation*}
 -\sum_{m=3}^{j}
 \sum_{\substack{i_1+\cdots+i_m=j}}
 L_1K_m\bigl(\Lp{i_1},\ldots,\Lp{i_m}\bigr).
 \end{equation*}
\end{enumerate}
The sums in parts {(2)} and {(3)} are indexed by the same compositions, and by
the definition of $\mathcal D_m$ their sum is $E_j$. Hence
$\Lp{j}=-A\Lp{j-1}+E_j$. When $j=2$,  {(2)} and {(3)} are vacuous, and thus
$E_2=0$.
\end{proof}
\begin{proof}[Proof of Theorem~\ref{thm:comparison}]

\emph{Step 1:} 
Let $S=\sum \|L_j(\phi,\ldots,\phi{)\|_X}$.
Since $S<\infty$, the
IBS converges and $\|\widetilde\eta\|_X\leq S$. In addition,
$\|\LRp{j}\|_X\leq\theta^{j-1}\|L_1\phi\|_X$, and thus the RIBS converges {(Theorem~\ref{thm:ribs})}. 

\emph{Step 2:} For $N\geq2$, let
\begin{equation*}
 \widetilde\eta_N=\sum_{j=1}^{N}\Lp{j},\quad
 \eta_{R,N}=\sum_{j=1}^{N}\LRp{j}.
\end{equation*}
Summing \eqref{eq:finite-identity} over $2\leq j\leq N$ and using
\begin{equation*}
 \sum_{j=2}^{N}\Lp{j}=\widetilde\eta_N-L_1\phi,\quad
 \sum_{j=2}^{N}\Lp{j-1}=\widetilde\eta_N-\Lp{N},
\end{equation*}
we obtain
\begin{equation*}
 (I+A)\widetilde\eta_N=L_1\phi+A\Lp{N}+\sum_{j=2}^{N}E_j .
\end{equation*}
By \eqref{eq:ribs-rec}, $\LRp{j}+A\LRp{j-1}=0$ for $j\geq2$, and the
same computation gives
\begin{equation*}
 (I+A)\eta_{R,N}=L_1\phi+A\LRp{N}.
\end{equation*}
Subtracting the above,
\begin{equation*}
 (I+A)(\widetilde\eta_N-\eta_{R,N})
 =A\bigl(\Lp{N}-\LRp{N}\bigr)+\sum_{j=2}^{N}E_j .
\end{equation*}
Since $N\to\infty$, the left-hand side tends to
$(I+A)(\widetilde\eta-\eta_R)$, since $I+A$ is bounded. The terms
$\Lp{N}$ and $\LRp{N}$ tend to zero, since both series converge, and
$A$ is bounded. Hence $\sum_{j\geq2}E_j$ converges and
\begin{equation}
 (I+A)(\widetilde\eta-\eta_R)=\sum_{j=2}^{\infty}E_j .
 \label{eq:difference-identity}
\end{equation}

\emph{Step 3:} Consider the family of vectors
\begin{equation*}
 \mathcal D_m\bigl(\Lp{i_1},\ldots,\Lp{i_m}\bigr),
 \quad m\geq3,\quad i_1,\ldots,i_m\geq1 .
\end{equation*}
By \eqref{eq:degree-defect-bound},  the sum of their norms satisfies
\begin{align*}
 &\sum_{m=3}^{\infty}\sum_{i_1,\ldots,i_m\geq1}
 \bigl\|\mathcal D_m\bigl(\Lp{i_1},\ldots,\Lp{i_m}\bigr)\bigr\|_X\\
 &\quad\leq\sum_{m=3}^{\infty}\|\mathcal D_m\|
 \sum_{i_1,\ldots,i_m\geq1}\|\Lp{i_1}\|_X\cdots\|\Lp{i_m}\|_X \\
 &\quad =\sum_{m=3}^{\infty}\|\mathcal D_m\|S^m\\
 &\quad\leq\nu\|L_1\|(1+\nu\|L_1\|)\sum_{m=3}^{\infty}\mu^{m-1}S^m ,
\end{align*}
which is finite since $\mu S<1$. The family is therefore 
summable, and its sum does not depend on the order of summation.
Grouping the terms according to $j=i_1+\cdots+i_m$ gives
$\sum_{j\geq2}E_j$. Grouping them according to $m$ gives
\begin{equation*}
 \sum_{m=3}^{\infty}\sum_{i_1,\ldots,i_m\geq1}
 \mathcal D_m\bigl(\Lp{i_1},\ldots,\Lp{i_m}\bigr).
\end{equation*}
For fixed $m$, the
inner sum is the limit as $N\to\infty$ of the sum over
$1\leq i_1,\ldots,i_m\leq N$, which equals
$\mathcal D_m(\widetilde\eta_N,\ldots,\widetilde\eta_N)$. Since $\mathcal D_m$ is bounded and
$\widetilde\eta_N\to\widetilde\eta$, this tends to
$\mathcal D_m(\widetilde\eta,\ldots,\widetilde\eta)$. Therefore
\begin{equation*}
 \sum_{j=2}^{\infty}E_j
 =\sum_{m=3}^{\infty}
 \mathcal D_m(\widetilde\eta,\ldots,\widetilde\eta).
\end{equation*}

\emph{Step 4: } By \eqref{eq:reduced-term}, $I+A$ is
invertible, and \eqref{eq:difference-identity} and Step 3 give
\begin{equation*} 
 \widetilde\eta-\eta_R
 =(I+A)^{-1}\sum_{m=3}^{\infty}
 \mathcal D_m(\widetilde\eta,\ldots,\widetilde\eta).
\end{equation*}
By \eqref{eq:resolvent-bound}, \eqref{eq:degree-defect-bound} and the fact that
$\mu\|\widetilde\eta\|_X<1$,
\begin{align*}
 \|\widetilde\eta-\eta_R\|_X
 &\leq\frac{1}{1-\theta}\sum_{m=3}^{\infty}
 \|\mathcal D_m\|\|\widetilde\eta\|_X^m
 \leq\frac{\nu\|L_1\|(1+\nu\|L_1\|)}{1-\theta}
 \sum_{m=3}^{\infty}\mu^{m-1}\|\widetilde\eta\|_X^m\\
 &=\frac{\mu^2\nu\|L_1\|(1+\nu\|L_1\|)\|\widetilde\eta\|_X^3}
 {(1-\theta)\bigl(1-\mu\|\widetilde\eta\|_X\bigr)} .
\end{align*}
This is the inequality in \eqref{eq:comparison}. 
\end{proof}

\begin{remark}
The data $\phi$ need not be in the range of the forward map
and $L_1$ need not satisfy $L_1K_1=I$.
\end{remark}

\section{Cancellations in the inverse Born series}
\label{sec:cancellation}

In this section we examine the combinatorial mechanism that allows for cancellations in the IBS.
Using an
identity introduced below, all but one of the $2^j-1$ terms
at $j$th order in the IBS cancel in pairs; the
surviving term defines the RIBS. The proof does not require convergence of either the IBS or RIBS. 

\subsection{Compositions and tree representation}
\label{sec:trees}

{For notational consistency, we write \(m\) in place of \(n\).} For fixed $m$, the inner sum in \eqref{eq:ibs-rec} runs over the
$\binom{j-1}{m-1}$ ordered compositions of $j$ into $m$ positive
integers, one for each choice of $m-1$ divisions among the $j-1$
groups. Summing over $m$ yields
\begin{equation}
 \sum_{m=2}^{j}\binom{j-1}{m-1}=2^{j-1}-1,
 \quad j\geq2.
 \label{eq:composition-count}
\end{equation}
Thus the $j$th nonlinear correction $L_{j+1}$ contains $2^j-1$
compositions. For example, the recurrence for $L_4$ contains seven
compositions: three with $K_2$, three with $K_3$ and one with
$K_4$. If the lower coefficients are expanded as well, each
occurrence of $L_3$ contributes its own three terms, and the fully
expanded quartic coefficient contains eleven terms.

The fully expanded terms can be represented by rooted trees. An
open leaf represents $L_1\phi$, and a filled internal vertex with
$m$ children represents $-L_1K_m$ applied to their values. The
children are ordered from left to right, because the forward
operators need not be symmetric. A tree is evaluated from its
leaves to its root, and all minus signs are carried by its
vertices, and thus a tree with $j$ open leaves represents one signed
composition in $L_j(\phi,\ldots,\phi)$. Plus signs between trees
add their complete values. Table~\ref{tab:diagram-rules}
summarizes the conventions used below, and
Figure~\ref{fig:ibs-trees} shows the IBS through cubic order.

\begin{table}[t]
\centering
\small
\begin{tabular}{@{}c@{\hspace{8mm}}p{.77\linewidth}@{}}
\hline
\textbf{Diagram} & \textbf{Meaning}\\[4pt]
\hline
\begin{tikzpicture}[baseline=(current bounding box.center)]
\draw[line width=.7pt] (0,.28)--(0,0);
\node[circle,draw,fill=white,minimum size=4.3pt,inner sep=0pt] at (0,0) {};
\end{tikzpicture}
& An open leaf represents $L_1\phi$.\\[8pt]
\begin{tikzpicture}[baseline=(current bounding box.center)]
\draw[line width=.7pt] (0,.38)--(0,.62);
\draw[line width=.7pt] (0,.38)--(-.7,-.38);
\draw[line width=.7pt] (0,.38)--(-.23,-.38);
{\draw[line width=.7pt,densely dotted] (-0.08,-.13)--(0.38,-.13);}
\draw[line width=.7pt] (0,.38)--(.7,-.38);
\node[circle,draw,fill=black,minimum size=4.3pt,inner sep=0pt] at (0,.38) {};
\end{tikzpicture}
& A filled vertex with $m$ children represents $-L_1K_m$, applied
to the values of its children in their left-to-right order. Each
internal vertex therefore carries one minus sign.\\[8pt]
\begin{tikzpicture}[baseline=(current bounding box.center)]
\draw[line width=.7pt] (.5,-.24)--(.5,.24);
\end{tikzpicture}
& An edge passes the value of a child to its parent. The stem above
the root carries the value of the complete composition. These lines
introduce no additional operator or factor.\\[8pt]

\begin{tikzpicture}[baseline=(current bounding box.center)]
\definecolor{ribsred}{RGB}{190,0,0}
\draw[line width=.7pt,ribsred] (-.65,.45)--(-.65,.62);
\draw[line width=.7pt,ribsred] (-.65,.45)--(-.88,.02);
\draw[line width=.7pt,ribsred] (-.65,.45)--(-.2,-.42);
\draw[line width=.7pt,ribsred] (-.88,.02)--(-1.1,-.42);
\draw[line width=.7pt,ribsred] (-.88,.02)--(-.65,-.42);
\node[circle,draw=ribsred,fill=ribsred,minimum size=4.3pt,inner sep=0pt] at (-.65,.45) {};
\node[circle,draw=ribsred,fill=ribsred,minimum size=4.3pt,inner sep=0pt] at (-.88,.02) {};
\node[circle,draw=ribsred,fill=white,minimum size=4.3pt,inner sep=0pt] at (-1.1,-.42) {};
\node[circle,draw=ribsred,fill=white,minimum size=4.3pt,inner sep=0pt] at (-.65,-.42) {};
\node[circle,draw=ribsred,fill=white,minimum size=4.3pt,inner sep=0pt] at (-.2,-.42) {};
\draw[line width=.7pt] (.65,.45)--(.65,.62);
\draw[line width=.7pt] (.65,.45)--(.2,-.42);
\draw[line width=.7pt] (.65,.45)--(.65,-.42);
\draw[line width=.7pt] (.65,.45)--(1.1,-.42);
\node[circle,draw,fill=black,minimum size=4.3pt,inner sep=0pt] at (.65,.45) {};
\node[circle,draw,fill=white,minimum size=4.3pt,inner sep=0pt] at (.2,-.42) {};
\node[circle,draw,fill=white,minimum size=4.3pt,inner sep=0pt] at (.65,-.42) {};
\node[circle,draw,fill=white,minimum size=4.3pt,inner sep=0pt] at (1.1,-.42) {};
\end{tikzpicture}
& In the cancellation figures, red denotes the contribution
retained by the RIBS and black denotes the other IBS terms. The
colors do not change the values or signs of the trees.\\[4pt]
\hline
\end{tabular}
\vspace{10pt}
\caption{Rules for reading the tree diagrams. Children are ordered
from left to right. A complete tree with $j$ open leaves represents
a homogeneous composition of degree $j$ in the data.}
\label{tab:diagram-rules}
\end{table}

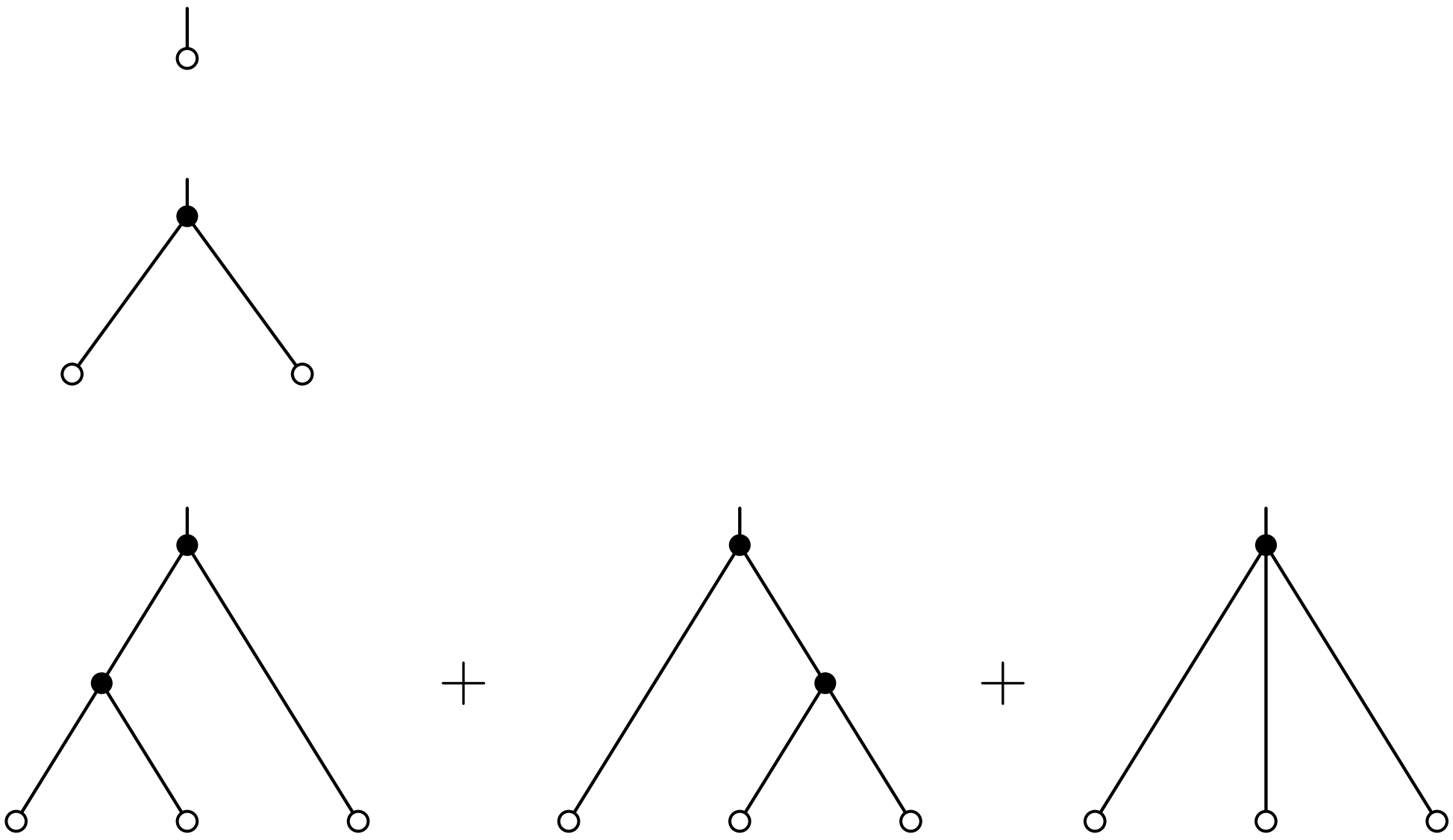
\begin{figure}[t]
\centering
\begingroup
\renewcommand{\Large}{\fontsize{14.4}{18}\selectfont}
\resizebox{.82\linewidth}{!}{%
\definecolor{ribsred}{RGB}{190,0,0}
\begin{tikzpicture}[
 x=1cm,y=-1cm,every node/.style={font=\normalsize,inner sep=1pt},
 edge/.style={line width=.7pt,line cap=round},
 vertex/.style={draw,fill=white,rounded corners=1pt,inner xsep=3pt,inner ysep=2.5pt},
 leaf/.style={fill=white,inner sep=2pt},
 dotvertex/.style={circle,draw=black,fill=black,minimum size=4.3pt,inner sep=0pt},
 openleaf/.style={circle,draw=black,fill=white,line width=.65pt,minimum size=4.3pt,inner sep=0pt}
]
\draw[edge,black] (5.450,0.420)--(5.450,0.800);
\draw[edge,black] (5.450,2.000)--(4.575,3.200);
\draw[edge,black] (5.450,2.000)--(6.325,3.200);
\draw[edge,black] (5.450,1.720)--(5.450,2.000);
\draw[edge,black] (4.800,5.550)--(4.150,6.600);
\draw[edge,black] (4.800,5.550)--(5.450,6.600);
\draw[edge,black] (5.450,4.500)--(4.800,5.550);
\draw[edge,black] (5.450,4.500)--(6.750,6.600);
\draw[edge,black] (5.450,4.220)--(5.450,4.500);
\draw[edge,black] (10.300,5.550)--(9.650,6.600);
\draw[edge,black] (10.300,5.550)--(10.950,6.600);
\draw[edge,black] (9.650,4.500)--(8.350,6.600);
\draw[edge,black] (9.650,4.500)--(10.300,5.550);
\draw[edge,black] (9.650,4.220)--(9.650,4.500);
\draw[edge,black] (13.650,4.500)--(12.350,6.600);
\draw[edge,black] (13.650,4.500)--(13.650,6.600);
\draw[edge,black] (13.650,4.500)--(14.950,6.600);
\draw[edge,black] (13.650,4.220)--(13.650,4.500);
\node[openleaf,draw=black] at (5.450,0.800) {};
\node[openleaf,draw=black] at (4.575,3.200) {};
\node[openleaf,draw=black] at (6.325,3.200) {};
\node[dotvertex,draw=black,fill=black] at (5.450,2.000) {};
\node[openleaf,draw=black] at (4.150,6.600) {};
\node[openleaf,draw=black] at (5.450,6.600) {};
\node[dotvertex,draw=black,fill=black] at (4.800,5.550) {};
\node[openleaf,draw=black] at (6.750,6.600) {};
\node[dotvertex,draw=black,fill=black] at (5.450,4.500) {};
\node[openleaf,draw=black] at (8.350,6.600) {};
\node[openleaf,draw=black] at (9.650,6.600) {};
\node[openleaf,draw=black] at (10.950,6.600) {};
\node[dotvertex,draw=black,fill=black] at (10.300,5.550) {};
\node[dotvertex,draw=black,fill=black] at (9.650,4.500) {};
\node[openleaf,draw=black] at (12.350,6.600) {};
\node[openleaf,draw=black] at (13.650,6.600) {};
\node[openleaf,draw=black] at (14.950,6.600) {};
\node[dotvertex,draw=black,fill=black] at (13.650,4.500) {};
\node[font=\Large,text=black] at (7.550,5.550) {$+$};
\node[font=\Large,text=black] at (11.650,5.550) {$+$};
\end{tikzpicture}%
}
\endgroup
\caption{The IBS through cubic order. From top to bottom, the rows
represent $L_1\phi$, $L_2(\phi,\phi)$ and $L_3(\phi,\phi,\phi)$;
the cubic coefficient is the sum of the three ordered trees in the
last row. Each filled vertex with $m$ children represents
$-L_1K_m$, and thus the trees include all signs.}
\label{fig:ibs-trees}
\end{figure}

The reduced trees, which correspond to the terms of the RIBS, have a single tree at each degree. For
$j\geq2$, its root is binary, its right child is a leaf, and its
left subtree is the reduced tree of the preceding degree, and thus every
internal vertex has a leaf as its right child. Such a tree is
called a left comb. It represents the repeated
application of $A$ in \eqref{eq:reduced-term}. It has $j$
leaves and $j-1$ internal vertices, and hence the sign
$(-1)^{j-1}$. Figure~\ref{fig:ribs-trees} shows the first three
reduced trees.

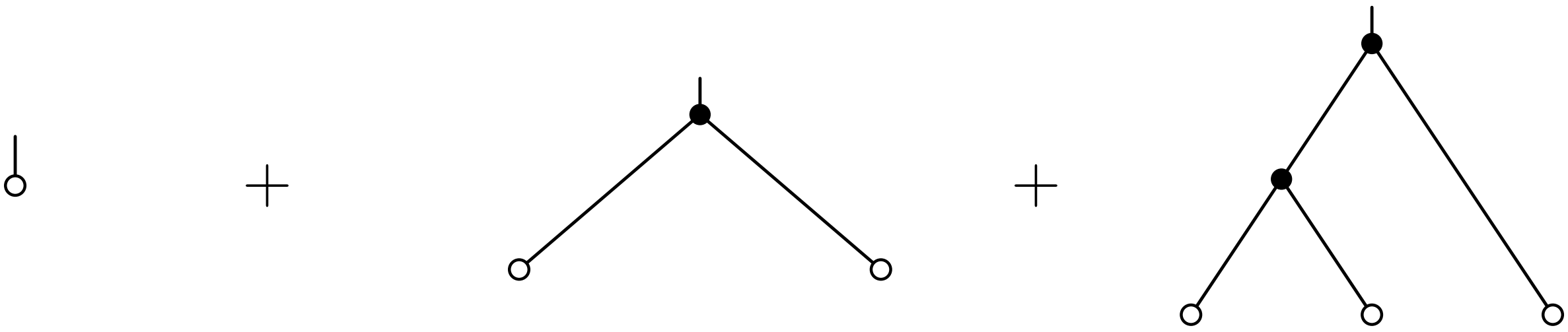
\begin{figure}[t]
\centering
\begingroup
\renewcommand{\Large}{\fontsize{14.4}{18}\selectfont}
\resizebox{\linewidth}{!}{%
\definecolor{ribsred}{RGB}{190,0,0}
\begin{tikzpicture}[
 x=1cm,y=-1cm,every node/.style={font=\normalsize,inner sep=1pt},
 edge/.style={line width=.7pt,line cap=round},
 vertex/.style={draw,fill=white,rounded corners=1pt,inner xsep=3pt,inner ysep=2.5pt},
 leaf/.style={fill=white,inner sep=2pt},
 dotvertex/.style={circle,draw=black,fill=black,minimum size=4.3pt,inner sep=0pt},
 openleaf/.style={circle,draw=black,fill=white,line width=.65pt,minimum size=4.3pt,inner sep=0pt}
]
\draw[edge,black] (2.700,1.720)--(2.700,2.100);
\draw[edge,black] (8.000,1.550)--(6.600,2.750);
\draw[edge,black] (8.000,1.550)--(9.400,2.750);
\draw[edge,black] (8.000,1.270)--(8.000,1.550);
\draw[edge,black] (12.500,2.050)--(11.800,3.100);
\draw[edge,black] (12.500,2.050)--(13.200,3.100);
\draw[edge,black] (13.200,1.000)--(12.500,2.050);
\draw[edge,black] (13.200,1.000)--(14.600,3.100);
\draw[edge,black] (13.200,0.720)--(13.200,1.000);
\node[openleaf,draw=black] at (2.700,2.100) {};
\node[openleaf,draw=black] at (6.600,2.750) {};
\node[openleaf,draw=black] at (9.400,2.750) {};
\node[dotvertex,draw=black,fill=black] at (8.000,1.550) {};
\node[openleaf,draw=black] at (11.800,3.100) {};
\node[openleaf,draw=black] at (13.200,3.100) {};
\node[dotvertex,draw=black,fill=black] at (12.500,2.050) {};
\node[openleaf,draw=black] at (14.600,3.100) {};
\node[dotvertex,draw=black,fill=black] at (13.200,1.000) {};

\node[font=\Large,text=black] at (4.650,2.100) {$+$};
\node[font=\Large,text=black] at (10.600,2.100) {$+$};
\end{tikzpicture}%
}
\endgroup
\caption{The first three terms of the RIBS,
$L_1\phi+L_2^R(\phi,\phi)+L_3^R(\phi,\phi,\phi)$.
Each degree contributes a single tree, which for degree at least
two is a left comb. The minus signs in the reduced recurrence
are included in the filled vertices.}
\label{fig:ribs-trees}
\end{figure}

\subsection{Exact cancellation}
\label{sec:tree-cancellation}

The linear and quadratic inverse operators agree:
\begin{align}
 L_1^R(\phi)&=L_1\phi,\nonumber\\
 L_2(\phi,\phi)=L_2^R(\phi,\phi)
 &=-L_1K_2(L_1\phi,L_1\phi).
 \label{eq:cancellation-second}
\end{align}
At third order, the IBS recurrence gives three compositions:
\begin{align}
 L_3(\phi,\phi,\phi)
 ={}&L_1K_2\bigl(L_1K_2(L_1\phi,L_1\phi),L_1\phi\bigr)
 \nonumber\\
 &+L_1K_2\bigl(L_1\phi,L_1K_2(L_1\phi,L_1\phi)\bigr)
 \nonumber\\
 &-L_1K_3(L_1\phi,L_1\phi,L_1\phi),
 \label{eq:third-full}
\end{align}
whereas the RIBS contains only the first:
\begin{equation}
 L_3^R(\phi,\phi,\phi)
 =L_1K_2\bigl(L_1K_2(L_1\phi,L_1\phi),L_1\phi\bigr).
 \label{eq:third-reduced}
\end{equation}
Consequently, the third order coefficients agree precisely when
\begin{equation}
 L_1K_3(L_1\phi,L_1\phi,L_1\phi)
 =L_1K_2\bigl(L_1\phi,L_1K_2(L_1\phi,L_1\phi)\bigr).
 \label{eq:cubic-cancellation}
\end{equation}
The second and third terms of \eqref{eq:third-full} then cancel. The order of
the arguments of $K_2$ is essential: the term retained in
\eqref{eq:third-reduced} and the quadratic composition in
\eqref{eq:cubic-cancellation} need not be equal.
Figure~\ref{fig:cubic-trees} shows these three compositions.
The two binary trees each have two internal vertices and a
positive sign. The ternary tree has one internal vertex and carries a
negative sign.

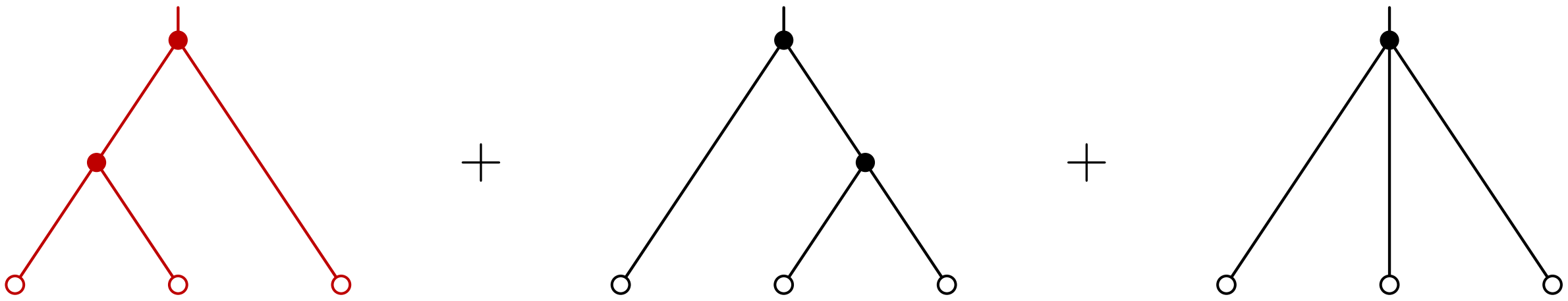
\begin{figure}[b]
\centering
\begingroup
\renewcommand{\Large}{\fontsize{14.4}{18}\selectfont}
\resizebox{\linewidth}{!}{%
\definecolor{ribsred}{RGB}{190,0,0}
\begin{tikzpicture}[
 x=1cm,y=-1cm,every node/.style={font=\normalsize,inner sep=1pt},
 edge/.style={line width=.7pt,line cap=round},
 vertex/.style={draw,fill=white,rounded corners=1pt,inner xsep=3pt,inner ysep=2.5pt},
 leaf/.style={fill=white,inner sep=2pt},
 dotvertex/.style={circle,draw=black,fill=black,minimum size=4.3pt,inner sep=0pt},
 openleaf/.style={circle,draw=black,fill=white,line width=.65pt,minimum size=4.3pt,inner sep=0pt}
]
\draw[edge,ribsred] (2.100,1.550)--(1.400,2.600);
\draw[edge,ribsred] (2.100,1.550)--(2.800,2.600);
\draw[edge,ribsred] (2.800,0.500)--(2.100,1.550);
\draw[edge,ribsred] (2.800,0.500)--(4.200,2.600);
\draw[edge,ribsred] (2.800,0.220)--(2.800,0.500);
\draw[edge,black] (8.700,1.550)--(8.000,2.600);
\draw[edge,black] (8.700,1.550)--(9.400,2.600);
\draw[edge,black] (8.000,0.500)--(6.600,2.600);
\draw[edge,black] (8.000,0.500)--(8.700,1.550);
\draw[edge,black] (8.000,0.220)--(8.000,0.500);
\draw[edge,black] (13.200,0.500)--(11.800,2.600);
\draw[edge,black] (13.200,0.500)--(13.200,2.600);
\draw[edge,black] (13.200,0.500)--(14.600,2.600);
\draw[edge,black] (13.200,0.220)--(13.200,0.500);
\node[openleaf,draw=ribsred] at (1.400,2.600) {};
\node[openleaf,draw=ribsred] at (2.800,2.600) {};
\node[dotvertex,draw=ribsred,fill=ribsred] at (2.100,1.550) {};
\node[openleaf,draw=ribsred] at (4.200,2.600) {};
\node[dotvertex,draw=ribsred,fill=ribsred] at (2.800,0.500) {};
\node[openleaf,draw=black] at (6.600,2.600) {};
\node[openleaf,draw=black] at (8.000,2.600) {};
\node[openleaf,draw=black] at (9.400,2.600) {};
\node[dotvertex,draw=black,fill=black] at (8.700,1.550) {};
\node[dotvertex,draw=black,fill=black] at (8.000,0.500) {};
\node[openleaf,draw=black] at (11.800,2.600) {};
\node[openleaf,draw=black] at (13.200,2.600) {};
\node[openleaf,draw=black] at (14.600,2.600) {};
\node[dotvertex,draw=black,fill=black] at (13.200,0.500) {};
\node[font=\Large,text=black] at (5.400,1.550) {$+$};
\node[font=\Large,text=black] at (10.600,1.550) {$+$};
\end{tikzpicture}%
}
\endgroup
\caption{The three signed trees in
$L_3(\phi,\phi,\phi)$. The red left comb represents
$L_3^R(\phi,\phi,\phi)$. The two black contributions cancel
under \eqref{eq:cubic-cancellation}: the right-nested binary
tree contains two negative vertices, whereas the ternary tree
contains one.}
\label{fig:cubic-trees}
\end{figure}

A sufficient condition for cancellation at all higher orders is
the identity
\begin{equation}
 L_1K_m(\eta_1,\ldots,\eta_m)
 =L_1K_2\bigl(\eta_1,
              L_1K_{m-1}(\eta_2,\ldots,\eta_m)\bigr),
 \quad m\geq3.
 \label{eq:ordered-cancellation}
\end{equation}
To compare the inverse operator coefficients, it is enough to require this
identity for arguments in $\operatorname{Ran}L_1$, since all $L_j(\phi,\ldots,\phi)$ belongs to this linear
subspace. The identity states that the reconstructed $m$th inverse Born
term can be obtained by reconstructing the last $m-1$ interactions
and inserting the result into the second argument of $K_2$. It is
an additional property of the forward operators and does not follow from
\eqref{eq:born-bound}. Section~\ref{sec:fixed-source} derives the condition for a fixed incident field under explicit assumptions on the
linear reconstruction.

\begin{proposition}\label{prop:ordered-cancellation}
Suppose \eqref{eq:ordered-cancellation} holds for every
$m\geq3$ and every $\eta_1,\ldots,\eta_m\in
\operatorname{Ran}L_1$. Then, for every $\phi\in Y$ and
$j\geq2$,
\begin{equation}
 L_j(\phi,\ldots,\phi)
 =-L_1K_2\bigl(L_{j-1}(\phi,\ldots,\phi),L_1\phi\bigr).
 \label{eq:full-becomes-reduced}
\end{equation}
Consequently, $L_j(\phi,\ldots,\phi)=
L_j^R(\phi,\ldots,\phi)$ for every $j\geq1$.
At each degree $j\geq2$, the $2^{j-1}-1$ compositions in
\eqref{eq:ibs-rec} form $2^{j-2}-1$ cancelling pairs and
one surviving composition.
\end{proposition}

\begin{proof}
We first record a consequence of \eqref{eq:ordered-cancellation}
that allows an interaction to be inserted in the last argument:
\begin{align}
 &L_1K_m\bigl(\eta_1,\ldots,\eta_{m-1},
                   L_1K_2(\eta_m,\eta_{m+1})\bigr)
 \nonumber\\
 &\quad=L_1K_{m+1}(\eta_1,\ldots,\eta_{m+1}),
 \quad m\geq2.
 \label{eq:terminal-insertion}
\end{align}
The case $m=2$ is \eqref{eq:ordered-cancellation} with three
arguments. For larger $m$, we apply that identity to separate the
first argument, use \eqref{eq:terminal-insertion} with $m$
replaced by $m-1$, and recombine; this proves
\eqref{eq:terminal-insertion} by induction. Every intermediate
argument remains in $\operatorname{Ran}L_1$.

We now prove \eqref{eq:full-becomes-reduced} by induction on $j$.
The case $j=2$ is \eqref{eq:cancellation-second}. Suppose that the
assertion holds through degree $j-1$. On the compositions of $j$
into at least two positive parts, other than $(j-1,1)$, define
\begin{equation}
 \iota_j(i_1,\ldots,i_m)=
 \begin{cases}
 (i_1,\ldots,i_{m-1},i_m-1,1),&i_m\geq2,\\
 (i_1,\ldots,i_{m-2},i_{m-1}+1),&i_m=1,\quad m\geq3.
 \end{cases}
 \label{eq:composition-involution}
\end{equation}
The first case splits the last part and the second merges the last
two parts. Each undoes the other, and thus $\iota_j^2=\mathrm{id}$ and no
composition is paired with itself; the excluded composition
$(j-1,1)$ is the only one that would give the one-part
composition $(j)$, which does not occur in \eqref{eq:ibs-rec}. If
the last part is $r\geq2$, then $r<j$, and the induction hypothesis
gives
\begin{equation*}
 L_r(\phi,\ldots,\phi)
 =-L_1K_2\bigl(L_{r-1}(\phi,\ldots,\phi),L_1\phi\bigr).
\end{equation*}
Substituting this expression into the summand indexed by such a
composition changes its sign, and \eqref{eq:terminal-insertion}
identifies the result with the negative of the summand indexed by
its image under $\iota_j$. Paired summands therefore cancel, and thus
$\iota_j$ is a sign-reversing involution, and the unpaired
composition $(j-1,1)$ contributes the right-hand side of
\eqref{eq:full-becomes-reduced}. This completes the induction. The
number of pairs is $(2^{j-1}-2)/2=2^{j-2}-1$, and since the linear
coefficients agree, \eqref{eq:full-becomes-reduced} also proves
equality with the RIBS at every order.
\end{proof}

The same identities act locally on the expanded trees. The complete pairing of trees can be read off from the root. At a
vertex with at least three children, place all children except the
first under a new vertex, as in \eqref{eq:ordered-cancellation}; at a
binary vertex with an internal right child, contract the edge to
that child instead; and at a binary vertex whose right child is a
leaf, continue into the left subtree. Splitting and contraction
are inverse to each other and leave the intervening vertices
unchanged. The only tree without a partner is the left comb
retained by the RIBS.

Equality of the coefficients can hold under a weaker
condition than the ordered identity. To see what is required,
isolate the term with composition $(j-1,1)$ in \eqref{eq:ibs-rec},
and in each remaining quadratic term substitute the inverse
recurrence for the second argument, whose degree is at least two.
The resulting expansion is indexed by the same compositions as the
terms containing $K_m$ with $m\geq3$, and combining these terms
gives the following finite identity, {which is equivalent to \eqref{eq:finite-identity},}
\begin{align}
 &L_j(\phi,\ldots,\phi)
 +L_1K_2\bigl(L_{j-1}(\phi,\ldots,\phi),L_1\phi\bigr)
 \nonumber\\*
 &\quad=\sum_{m=3}^{j}
 \sum_{\substack{i_1+\cdots+i_m=j}}
 \mathcal D_m\bigl(
 L_{i_1}(\phi,\ldots,\phi),\ldots,
 L_{i_m}(\phi,\ldots,\phi)\bigr),
 \label{eq:coefficient-cancellation}
\end{align}
for $j\geq2$, where  $\mathcal D_m$
is defined by \eqref{eq:degree-defect}. We omit the argument here.} The left-hand side of the identity measures the
failure of the full coefficients to satisfy the reduced
recurrence, and its right-hand side collects the defects $\mathcal
D_m$, which need not be the residuals of individual pairs under
$\iota_j$: several contributions of the same degree can cancel
together without satisfying the ordered identities individually.

\begin{proposition}\label{prop:cancellation}
The equalities
\begin{equation}
 L_j(\phi,\ldots,\phi)=L_j^R(\phi,\ldots,\phi)
 \quad\text{for every $\phi\in Y$ and $j\geq1$}
 \label{eq:coefficient-equality}
\end{equation}
hold if and only if
\begin{equation}
 L_1K_m(\eta,\ldots,\eta)
 =L_1K_2\bigl(\eta,L_1K_{m-1}(\eta,\ldots,\eta)\bigr)
 \label{eq:cancellation}
\end{equation}
for every $\eta\in\operatorname{Ran}L_1$ and $m\geq3$.
From \eqref{eq:born-bound}, these conditions are also equivalent
to equality of the convergent IBS and RIBS sums.
\end{proposition}

\begin{proof}
Suppose \eqref{eq:cancellation} holds. For fixed $j$ and $\phi$,
the finite sum
$\sum_{i=1}^{j}t^iL_i(\phi,\ldots,\phi)$ belongs to
$\operatorname{Ran}L_1$ for every scalar $t$.
Consequently,
\begin{equation}
 \mathcal D_m\left(
 \sum_{i=1}^{j}t^iL_i(\phi,\ldots,\phi),\ldots,
 \sum_{i=1}^{j}t^iL_i(\phi,\ldots,\phi)\right)=0.
 \label{eq:diagonal-coefficient-proof}
\end{equation}
The coefficient of $t^j$ is precisely the inner sum in
\eqref{eq:coefficient-cancellation}. Each such sum therefore
vanishes, and \eqref{eq:full-becomes-reduced} follows; induction
proves \eqref{eq:coefficient-equality}.

Conversely, suppose \eqref{eq:coefficient-equality} holds.
The cubic formulas imply
$\mathcal D_3(L_1\phi,L_1\phi,L_1\phi)=0$ for every
$\phi\in Y$, which proves \eqref{eq:cancellation} for $m=3$
on $\operatorname{Ran}L_1$. Suppose the statement has been proved
for $3\leq m<p$. The argument based on
\eqref{eq:diagonal-coefficient-proof} shows that, for $j=p$, all
sums with $m<p$ in \eqref{eq:coefficient-cancellation} vanish,
leaving only $\mathcal D_p(L_1\phi,\ldots,L_1\phi)$. The left-hand
side is zero, because the IBS coefficients agree with the RIBS
coefficients and hence satisfy the reduced recurrence. Thus
\eqref{eq:cancellation} holds for $m=p$, and necessity follows by
induction.

Equality of the coefficients implies equality of the sums wherever
they converge. Conversely, equality of the sums near zero, applied
to the data $t\phi$, implies equality of every coefficient by the
uniqueness of the coefficients of a convergent power series. A
common neighborhood of convergence exists by
Theorem~\ref{thm:ribs} and the convergence theorem of \cite[Theorem 2.2]{HoskinsSchotland2022}.
\end{proof}

\section{Application to the inverse scattering problem}
\label{sec:scattering}

We consider the inverse scattering problem for a scalar field of recovering the scattering potential from far-field data. The IBS for this problem was studied in \cite{KilgoreMoskowSchotland2012}. 

\subsection{Forward problem}

Let $B_a\subset\mathbb R^d$ be the ball of radius $a$ centered
at the origin. For $k>0$ and an incident direction
${\hat\vartheta}\in\mathbb S^{d-1}$, the field satisfies
\begin{equation}
 \Delta u(x,{\hat\vartheta})+k^2\left(1+\eta(x)\right)u(x,{\hat\vartheta})=0,
 \quad x\in\mathbb R^d.
 \label{eq:helmholtz}
\end{equation}
Here the scattering potential $\eta\in L^\infty(B_a)$ is taken to be extended by zero outside $B_a$.
We decompose the field into its incident and scattered parts,
\begin{equation}
 u(x,{\hat\vartheta})=u_i(x,{\hat\vartheta})+u_s(x,{\hat\vartheta}),
 \quad u_i(x,{\hat\vartheta})=e^{ik{\hat\vartheta}\cdot x}.
 \label{eq:incident-field}
\end{equation}
The scattered field $u_s$ satisfies the Sommerfeld radiation condition
\begin{equation}
 \lim_{r\to\infty}r^{(d-1)/2}
 \left(\frac{\partial u_s}{\partial r}-iku_s\right)=0,
 \quad r=|x|,
 \label{eq:radiation}
\end{equation}
uniformly in $\widehat x=x/|x|\in\mathbb S^{d-1}$.
The scattering amplitude $\phi$ is defined by
\begin{equation}
 u_s(x,{\hat\vartheta})=\frac{e^{ik|x|}}{|x|^{(d-1)/2}}
 \left[\phi(\widehat x,{\hat\vartheta})+O(|x|^{-1})\right],
 \quad |x|\to\infty.
 \label{eq:amplitude-definition}
\end{equation}

The outgoing Green's function for $-(\Delta+k^2)$ is given by
\begin{equation}
 G_k(x)=\frac{i}{4}
 \left(\frac{k}{2\pi|x|}\right)^{(d-2)/2}
 H^{(1)}_{(d-2)/2}(k|x|) ,
 \label{eq:helmholtz-green}
\end{equation}
where $H^{(1)}_{(d-2)/2}$ is the Hankel function of the first kind.
The field satisfies the Lippmann-Schwinger equation
\begin{equation}
 u(x,{\hat\vartheta})=e^{ik\theta\cdot x}
 +k^2\int_{B_a}G_k(x-y)\eta(y)u(y,{\hat\vartheta})\,dy.
 \label{eq:scattering-integral}
\end{equation}
The large-argument expansion of the Hankel function
\cite[\S10.17]{DLMF} gives
\begin{align}
 G_k(x-y)
 &=\frac{e^{ik|x|}}{|x|^{(d-1)/2}}
 \left[\gamma_d(k)e^{-ik\widehat x\cdot y}
       +O(|x|^{-1})\right],
 \label{eq:green-far-field}\\
 \gamma_d(k)
 &=\frac{e^{i\pi(3-d)/4}k^{(d-3)/2}}
 {2(2\pi)^{(d-1)/2}}.
 \label{eq:far-field-constant}
\end{align}
The remainder is uniform in $y\in B_a$ and $\widehat x\in\mathbb
S^{d-1}$, and substitution into \eqref{eq:scattering-integral}
yields
\begin{equation}
 \phi(\widehat x,{\hat\vartheta})
 =\gamma_d(k)k^2\int_{B_a}
 e^{-ik\widehat x\cdot y}\eta(y)u(y,{\hat\vartheta})\,dy.
 \label{eq:scattering-amplitude}
\end{equation}
In particular, $\gamma_2(k)=e^{i\pi/4}/\sqrt{8\pi k}$ and
$\gamma_3(k)=1/(4\pi)$.

Inserting \eqref{eq:scattering-integral} in
\eqref{eq:scattering-amplitude} and iterating gives the Born series
\eqref{eq:forward}, with the forward operators for $m\ge 2$,
\begin{align}
 &K_m(\eta_1,\ldots,\eta_m)(\widehat x,{\hat\vartheta})
 \nonumber\\
 &\quad=\gamma_d(k)k^{2m}
 \int_{B_a^m}e^{-ik\widehat x\cdot y_1+ ik{\hat\vartheta}\cdot y_m}
\prod_{j=1}^{m-1}G_k(y_j-y_{j+1})
 \prod_{j=1}^{m}\eta_j(y_j)
 \,dy_1\cdots dy_m . 
 \label{eq:scattering-born}
\end{align}
The product of Green's functions is defined to be one when $m=1$. 
We take
\begin{equation}
 X=L^\infty(B_a;\mathbb C),\quad
 Y=C(\mathbb S^{d-1}\times\mathbb S^{d-1};\mathbb C),
 \label{eq:scattering-spaces}
\end{equation}
with the supremum norms. 

\begin{proposition}\label{prop:scattering}
The operators \eqref{eq:scattering-born} satisfy
\eqref{eq:born-bound} with
\begin{equation}
 \mu=k^2\sup_{x\in B_a}\int_{B_a}|G_k(x-y)|\,dy,
 \quad
 \nu=|\gamma_d(k)|k^2|B_a|.
 \label{eq:scattering-constants}
\end{equation}
For every $d\geq2$, the first constant is given explicitly by
\begin{equation}
 \mu=\frac{\pi}{2^{d/2}\Gamma(d/2)}
 \int_0^{ka}t^{d/2}
 \left|H^{(1)}_{(d-2)/2}(t)\right|\,dt.
 \label{eq:scattering-mu}
\end{equation}
If $\mu\|\eta\|_{L^\infty}<1$, the Born series converges 
in $Y$ to the scattering amplitude \eqref{eq:scattering-amplitude}.
\end{proposition}

\begin{proof}
The singularity of $G_k$ at the origin is logarithmic for $d=2$
and of order $|x|^{2-d}$ for $d\geq3$ \cite[\S10.7]{DLMF}, and thus $\mu$ 
is finite. Integrating the 
absolute values of the interior kernels of \eqref{eq:scattering-born}successively, gives
\begin{align}
 \|K_m(\eta_1,\ldots,\eta_m)\|_Y
 &\leq |\gamma_d(k)|k^{2m}|B_a|
 \left(\frac{\mu}{k^2}\right)^{m-1}
 \prod_{j=1}^{m}\|\eta_j\|_{L^\infty}
 \nonumber\\
 &=\nu\mu^{m-1}\prod_{j=1}^{m}\|\eta_j\|_{L^\infty}.
 \label{eq:scattering-operator-bound}
\end{align}
For $m=1$ we have $\|K_1\|=\nu$.

  Now
\begin{equation}
 \sup_{x\in B_a}\int_{B_a}|G_k(x-y)|\,dy
 =\int_{B_a}|G_k(y)|\,dy ,
 \label{eq:centered-green-bound}
\end{equation}
from which we obtain
\eqref{eq:scattering-mu}. 
Finally, the integral operator in
\eqref{eq:scattering-integral}, restricted to $B_a$, has norm at
most $\mu\|\eta\|_{L^\infty}$. When this quantity is less than
one, the Neumann series defines the outgoing solution and
converges uniformly with respect to the incident direction.
\end{proof}
{To evaluate $\mu$, we use 
\begin{equation}
{ \left|H^{(1)}_{(d-2)/2}(t)\right|^2
 =\frac{8}{\pi^2}\int_0^\infty
 \cosh((d-2)s)\,\mathrm K_0(2t\sinh s)\,ds,
 \quad t>0,}
 \label{eq:nicholson}
\end{equation}
{where $\mathrm K_0$ is the modified Bessel function of the second kind.} For $d=2$, the constants are
\begin{equation}
 \mu=\frac{\pi}{2}\int_0^{ka}t|H_0^{(1)}(t)|\,dt,
 \quad
 \nu=\frac{\pi k^2a^2}{\sqrt{8\pi k}} ,
 \label{eq:scattering-2d}
\end{equation}
and for $d=3$, 
\begin{equation}
 \mu=\frac{k^2a^2}{2},\quad
 \nu=\frac{k^2a^3}{3}.
 \label{eq:scattering-3d}
\end{equation}

\subsection{The inverse problem}

The inverse problem is to determine $\eta$ from the complex
amplitude $\phi(\widehat x,{\hat\vartheta})$ for all
$\widehat x,{\hat\vartheta}\in\mathbb S^{d-1}$ at the fixed wavenumber
$k$. The first forward operator has the form
\begin{equation}
 (K_1\eta)(\widehat x,{\hat\vartheta})
 =\gamma_d(k)k^2\widehat\eta\bigl(k(\widehat x-{\hat\vartheta})\bigr),
 \quad
 \widehat\eta(\xi)=\int_{B_a}e^{-i\xi\cdot y}\eta(y)\,dy.
 \label{eq:scattering-linear}
\end{equation}
For $d\geq2$, the vectors $k(\widehat x-{\hat\vartheta})$ fill the closed
ball of radius $2k$. 

$K_1$ is a compact operator and since $X$ is infinite dimensional, no bounded operator
$L_1:Y\to X$ can satisfy $L_1K_1=I$ on all of $X$. We therefore
choose a bounded regularized inverse $L_1$ and construct the reduced inverse operators according to \eqref{eq:ribs-rec}.

By Proposition~\ref{prop:scattering}, the above problem fits the
setting of Section~\ref{sec:main}. In particular, the RIBS
converges provided
\begin{equation}
 \mu\nu\|L_1\|\,\|L_1\phi\|_{L^\infty(B_a)}<1 .
 \label{eq:scattering-reduced-condition}
\end{equation}
For the exact
amplitude generated by $\eta$, Theorem~\ref{thm:absolute} holds
under \eqref{eq:quarter-condition} and
\eqref{eq:ribs-error-condition}; its regularization prefactor is
independent of the amplitude, and its cubic term depends only on
$\mu$, $\nu$ and $\|L_1\|$. The general estimate
\eqref{eq:absolute-general} requires only
\eqref{eq:scattering-reduced-condition} and
$\mu\|\eta\|_{L^\infty}<1$, and Theorem~\ref{thm:comparison} applies
whenever, in addition,
$\mu\sum_{j}\|L_j(\phi,\ldots,\phi)\|_{L^\infty}<1$.

The conditions on the data $\phi$ can be replaced by conditions on the coefficient $\eta$
alone. If $\mu\|\eta\|_{L^\infty}<1$, then \eqref{eq:forward} and
\eqref{eq:born-bound} give
\begin{equation}
 \|L_1\phi\|_{L^\infty}\leq\|L_1\|\sum_{m=1}^{\infty}\nu\mu^{m-1}\|\eta\|_{L^\infty}^m
 =\frac{\nu\|L_1\|\,\|\eta\|_{L^\infty}}{1-\mu\|\eta\|_{L^\infty}}.
 \label{eq:scattering-data-bound}
\end{equation}
Inserting this bound into $\theta=\mu\nu\|L_1\|\,\|L_1\phi\|_{L^\infty}$ shows that
$\theta<1$, and hence that the forward and reduced series converge, whenever
\begin{equation}
 \mu\|\eta\|_{L^\infty}\bigl(1+\nu^2\|L_1\|^2\bigr)<1 ,
 \label{eq:scattering-coefficient-condition}
\end{equation}
since this condition also implies $\mu\|\eta\|_{L^\infty}<1$. In the same way,
\eqref{eq:quarter-condition} holds whenever
\begin{equation}
 \mu\|\eta\|_{L^\infty}\bigl(1+4\nu^2\|L_1\|^2\bigr)\leq1 .
 \label{eq:scattering-quarter-condition}
\end{equation}
These conditions are far more restrictive than the conditions on the data,
because the bound $\|L_1\phi\|_{L^\infty}\leq\|L_1\|\,\|\phi\|_Y$ does not use the
fact that $L_1K_1\eta$ is close to $\eta$. When the data are available,
\eqref{eq:scattering-reduced-condition} and \eqref{eq:quarter-condition}
should therefore be checked directly.

\subsection{Cancellation for a fixed incident field}
\label{sec:fixed-source}

We consider a fixed incident direction $\theta$ and write
$u_i(x)=e^{ik{\hat\vartheta}\cdot x}$. In this subsection, $K_m$ denotes the
restriction of \eqref{eq:scattering-born} to this incident field, the
data space is $Y=C(\mathbb S^{d-1};\mathbb C)$ and $L_1:Y\to X$ is a
bounded operator.
Let $\mathcal G$ and $\mathcal F$ denote the maps,
\begin{equation*}
 \mathcal Gf(x)=k^2\int_{B_a}G_k(x-y)f(y)\,dy,
 \quad
 \mathcal Ff(\widehat x)=\gamma_d(k)k^2\int_{B_a}
 e^{-ik\widehat x\cdot y}f(y)\,dy ,
\end{equation*}
so that $\|\mathcal G\|\leq\mu$ and $\|\mathcal F\|\leq\nu$. 
Then in this notation,
\eqref{eq:scattering-born} becomes
\begin{equation}
 K_m(\eta_1,\ldots,\eta_m)
 =\mathcal F\eta_1\mathcal G\eta_2\mathcal G\cdots
 \mathcal G\eta_mu_i ,
 \label{eq:fixed-source-operators}
\end{equation}
where functions act by multiplication. For example, $\mathcal F\eta_1\mathcal G\eta_2u_i$ is $\mathcal F$
applied to $\eta_1\cdot\mathcal G(\eta_2u_i)$. 
We note that the function
$\eta_2\mathcal G\eta_3\cdots\mathcal G\eta_mu_i$ is the source of the
corresponding $(m-1)$st-order scattered field.

We first compute the difference between the IBS and RIBS at third order. Let $\eta=L_1\phi$.
By \eqref{eq:third-full} and \eqref{eq:third-reduced}, the third order
coefficients of the IBS and the RIBS differ by the two compositions
$L_1K_2\bigl(\eta,L_1K_2(\eta,\eta)\bigr)$ and
$-L_1K_3(\eta,\eta,\eta)$. By \eqref{eq:fixed-source-operators}, they
are given by $L_1\mathcal F\eta\mathcal Gu_iL_1\mathcal F\eta\mathcal G\eta u_i$
and $-L_1\mathcal F\eta\mathcal G\eta\mathcal G\eta u_i$. Hence
\begin{equation}
 L_3(\phi,\phi,\phi)-L_3^R(\phi,\phi,\phi)
 =L_1\mathcal F\eta\mathcal G(u_iL_1\mathcal F-I)\eta\mathcal G\eta u_i .
 \label{eq:fixed-source-cubic-residual}
\end{equation}
In general, the 
difference in the coefficients is governed by the error $u_iL_1\mathcal F-I$. To see this, we
note that a similar idea applies at every order. By
\eqref{eq:degree-defect} and \eqref{eq:fixed-source-operators},
\begin{equation}
 \mathcal D_m(\eta_1,\ldots,\eta_m)
 =L_1\mathcal F\eta_1\mathcal G(u_iL_1\mathcal F-I)
 \eta_2\mathcal G\eta_3\cdots\mathcal G\eta_mu_i .
 \quad m\geq3 ,
 \label{eq:fixed-source-general-residual}
\end{equation}
Putting 
\begin{equation*}
 q=u_i^{-1}\eta_{2}\mathcal G\eta_{3}\cdots\mathcal G\eta_mu_i ,
\end{equation*}
we have $L_1\mathcal Fu_iq=L_1K_1q$, so that
$(u_iL_1\mathcal F-I)u_iq=u_i(L_1K_1-I)q$. Then $\mathcal D_m$
\eqref{eq:fixed-source-general-residual} is therefore controlled by
the error $u_iL_1\mathcal F-I$. This leads to the
following quantitative form of the cancellation.

\begin{proposition}\label{prop:fixed-source}
Let $K_m$ have the product form \eqref{eq:fixed-source-operators},
with $\|\mathcal G\|\leq\mu$ and $\|\mathcal F\|\leq\nu$, and let
$\delta\geq0$ be such that
\begin{equation}
 \|(L_1K_1-I)q\|_X\leq\delta\|q\|_X
 \label{eq:fixed-source-approximate}
\end{equation}
for every $q=u_i^{-1}\eta_2\mathcal G\eta_3\cdots\mathcal G\eta_mu_i$
with $m\geq3$ and $\eta_2,\ldots,\eta_m\in\operatorname{Ran}L_1$. Then
\begin{equation}
 \|\mathcal D_m(\eta_1,\ldots,\eta_m)\|_X
 \leq\delta\nu\|L_1\|\mu^{m-1}\prod_{k=1}^{m}\|\eta_k\|_X ,
 \quad \eta_1,\ldots,\eta_m\in\operatorname{Ran}L_1 .
 \label{eq:fixed-source-defect-bound}
\end{equation}
In particular,
$\|L_3(\phi,\phi,\phi)-L_3^R(\phi,\phi,\phi)\|_X
\leq\delta\mu^2\nu\|L_1\|\,\|L_1\phi\|_X^3$, and under the hypotheses
of Theorem~\ref{thm:comparison},
\begin{equation}
 \|\widetilde\eta-\eta_R\|_X
 \leq
 \frac{\delta\mu^2\nu\|L_1\|\,\|\widetilde\eta\|_X^3}
 {(1-\theta)\bigl(1-\mu\|\widetilde\eta\|_X\bigr)} .
 \label{eq:fixed-source-comparison}
\end{equation}
If $\delta=0$, then
$L_j(\phi,\ldots,\phi)=L_j^R(\phi,\ldots,\phi)$ for every $j\geq1$
and $\phi\in Y$.
\end{proposition}

\begin{proof}
Let $\eta_1,\ldots,\eta_m\in\operatorname{Ran}L_1$. We then have that
\eqref{eq:fixed-source-general-residual} and
\eqref{eq:fixed-source-approximate} give
\begin{equation*}
 \|\mathcal D_m(\eta_1,\ldots,\eta_m)\|_X
 \leq\|L_1\|\nu\|\eta_1\|_X\mu\,\|(L_1K_1-I)q\|_X
 \leq\delta\nu\|L_1\|\mu\|\eta_1\|_X\|q\|_X ,
\end{equation*}
and $\|q\|_X\leq\mu^{m-2}\prod_{k=2}^{m}\|\eta_k\|_X$. This proves
\eqref{eq:fixed-source-defect-bound}, and the cubic estimate is the
case $m=3$. Under the hypotheses of Theorem~\ref{thm:comparison}, its
proof gives $(I+A)(\widetilde\eta-\eta_R)=\mathcal D(\widetilde\eta)$.
The sum $\widetilde\eta$ is the limit of the partial sums
$\widetilde\eta_N\in\operatorname{Ran}L_1$, and thus
\eqref{eq:fixed-source-defect-bound} extends to
$\mathcal D_m(\widetilde\eta,\ldots,\widetilde\eta)$. Summing over
$m\geq3$ and using \eqref{eq:resolvent-bound} gives
\eqref{eq:fixed-source-comparison}. If $\delta=0$, then
\eqref{eq:fixed-source-defect-bound} shows that
\eqref{eq:ordered-cancellation} holds on $\operatorname{Ran}L_1$, and
Proposition~\ref{prop:ordered-cancellation} gives the equality of the
coefficients.
\end{proof}

Since $\|L_1K_1-I\|\leq1+\nu\|L_1\|$, condition
\eqref{eq:fixed-source-approximate} always holds with
$\delta=1+\nu\|L_1\|$, and \eqref{eq:fixed-source-comparison} then
reduces to \eqref{eq:comparison}. The proposition thus replaces the
factor $1+\nu\|L_1\|$ in Theorem~\ref{thm:comparison} by the relative
error $\delta$. In this setting, a small $\delta$ cannot come
from a bound on $\|L_1K_1-I\|$, since the fixed-incidence far-field operator
on $L^\infty(B_a)$ has a nontrivial kernel.

For the full angular data discussed earlier, the errors are not
controlled by $L_1K_1-I$ alone. That is,
the fixed-illumination
argument does not establish the cancellation identities, and Section~\ref{sec:numerics} shows that they
fail in a numerical example. 

\subsection{Order-by-order comparison}
\label{sec:order-by-order}

Theorem~\ref{thm:comparison} and Proposition~\ref{prop:fixed-source}
bound the difference between the sums of the IBS and the RIBS. When
a tolerance $\varepsilon$ is prescribed, it is also useful to know
at which orders the two series differ by more than $\varepsilon$,
and how small the cancellation error $\delta$ of
Proposition~\ref{prop:fixed-source} must be for this not to happen.
We therefore estimate the difference
\begin{equation*}
 d_j=L_j(\phi,\ldots,\phi)-L_j^R(\phi,\ldots,\phi)
\end{equation*}
at each order. As in the proof of Theorem~\ref{thm:comparison},
$d_1=d_2=0$ and $d_j+Ad_{j-1}=E_j$ for $j\geq2$, where $E_j$ is the
right-hand side of \eqref{eq:coefficient-cancellation}. Hence
\begin{equation}
 d_j=\sum_{k=3}^{j}(-A)^{j-k}E_k,
 \quad j\geq3,
 \label{eq:dj-sum}
\end{equation}
and in particular $d_3=\mathcal D_3(L_1\phi,L_1\phi,L_1\phi)$. We
write
\begin{equation*}
 \lambda=\nu\|L_1\|,\qquad
 \tau=\mu\|L_1\phi\|_X,
\end{equation*}
so that $\theta=\lambda\tau$.

The above bounds are expressed in terms of the trees of
Section~\ref{sec:trees}. Let $\mathcal T_j$ denote the set of these
trees with $j$ open leaves, so that $L_j(\phi,\ldots,\phi)$ is the sum
of the values of the trees in $\mathcal T_j$. For a tree $T$, let $v(T)$ denote its
number of internal vertices. Following the left edge of a tree from
its root, one passes through binary vertices whose right children
are leaves, until one reaches a vertex $B$ that is not of this
kind. The vertices passed form a left comb. The vertex $B$ is a leaf
only for the left comb itself; otherwise it has $m\geq3$ children,
or it is binary and its right child is an internal vertex. Let
$\mathcal S_j\subset\mathcal T_j$ denote the set of trees with $j$
leaves for which $B$ has at least three children, and define the
polynomials
\begin{equation}
 P_j(\lambda)=\sum_{T\in\mathcal T_j}\lambda^{v(T)},
 \qquad
 R_j(\lambda)=\sum_{T\in\mathcal S_j}\lambda^{v(T)} .
 \label{eq:tree-polynomials}
\end{equation}
Thus $P_j(1)=|\mathcal T_j|$, and the first polynomials $R_j$ are
listed in Table~\ref{tab:order-polynomials}.

\begin{lemma}\label{lem:tree-weights}
For $j\geq1$,
\begin{equation}
 \|L_j(\phi,\ldots,\phi)\|_X\leq\mu^{j-1}\|L_1\phi\|_X^j\,P_j(\lambda),
 \label{eq:coefficient-tree-bound}
\end{equation}
and for $j\geq2$,
\begin{equation}
 P_j(\lambda)-\lambda^{j-1}=(1+\lambda)R_j(\lambda).
 \label{eq:tree-polynomial-identity}
\end{equation}
\end{lemma}

\begin{proof}
By \eqref{eq:born-bound}, a vertex with $m$ children contributes a
factor $\|L_1K_m\|\leq\lambda\mu^{m-1}$. A tree with $j$ leaves has
$v(T)+j-1$ edges below its vertices, and thus the exponents $m-1$ add up
to $j-1$, and the value of the tree is bounded by
$\lambda^{v(T)}\mu^{j-1}\|L_1\phi\|_X^j$. Summing over
$\mathcal T_j$ gives \eqref{eq:coefficient-tree-bound}. For
\eqref{eq:tree-polynomial-identity}, the left comb has $j-1$
vertices. Replacing a vertex $B$ with children $c_1,\ldots,c_m$,
$m\geq3$, by a binary vertex whose children are $c_1$ and a new
vertex with children $c_2,\ldots,c_m$ is the splitting that
corresponds to \eqref{eq:ordered-cancellation} and pairs the trees at
the end of Section~\ref{sec:tree-cancellation}. It maps $\mathcal S_j$ one-to-one
onto the trees in which $B$ is binary with an internal right child,
and it adds one vertex. Hence the trees other than the left comb
contribute $(1+\lambda)R_j(\lambda)$.
\end{proof}

\begin{proposition}\label{prop:order-by-order}
Let $j\geq3$, and suppose that there is a constant $\kappa>0$ such
that
\begin{equation}
 \|\mathcal D_m(u_1,\ldots,u_m)\|_X
 \leq\kappa\lambda\mu^{m-1}\prod_{i=1}^{m}\|u_i\|_X
 \label{eq:kappa-defect}
\end{equation}
for $3\leq m\leq j$ and $u_1,\ldots,u_m\in\operatorname{Ran}L_1$.
Then
\begin{equation}
 \|d_j\|_X\leq\kappa\,\mu^{j-1}\|L_1\phi\|_X^j\,R_j(\lambda).
 \label{eq:dj-bound}
\end{equation}
The hypothesis holds with $\kappa=1+\lambda$ in general, by
\eqref{eq:degree-defect-bound}, and with $\kappa=\delta$ under the
hypotheses of Proposition~\ref{prop:fixed-source}, by
\eqref{eq:fixed-source-defect-bound}.
\end{proposition}

\begin{proof}
The coefficients $L_i(\phi,\ldots,\phi)$ lie in
$\operatorname{Ran}L_1$. If $i_1+\cdots+i_m=k$, then
$(m-1)+\sum_r(i_r-1)=k-1$, and thus \eqref{eq:kappa-defect} and
\eqref{eq:coefficient-tree-bound} give
\begin{equation*}
 \bigl\|\mathcal D_m\bigl(L_{i_1}(\phi,\ldots,\phi),\ldots,
 L_{i_m}(\phi,\ldots,\phi)\bigr)\bigr\|_X
 \leq\kappa\lambda\mu^{k-1}\|L_1\phi\|_X^k\,
 P_{i_1}(\lambda)\cdots P_{i_m}(\lambda).
\end{equation*}
Since $\|A\|\leq\theta=\lambda\mu\|L_1\phi\|_X$, \eqref{eq:dj-sum}
gives
\begin{equation*}
 \|d_j\|_X\leq\kappa\mu^{j-1}\|L_1\phi\|_X^j
 \sum_{k=3}^{j}\lambda^{j-k}\,\lambda
 \sum_{m=3}^{k}
 \sum_{\substack{i_1+\cdots+i_m=k\\i_1,\ldots,i_m\geq1}}
 P_{i_1}(\lambda)\cdots P_{i_m}(\lambda).
\end{equation*}
In this sum, $\lambda^{j-k}$ accounts for a left comb with $j-k$
vertices, $\lambda$ for a vertex $B$ with $m\geq3$ children, and the
product for the subtrees of $B$. Each tree in $\mathcal S_j$ arises
exactly once, and thus the sum is $R_j(\lambda)$.
\end{proof}

\begin{table}[htbp]
\centering
\begin{tabular}{rl}
\hline
$j$ & $R_j(\lambda)$\\
\hline
3 & $\lambda$\\
4 & $4\lambda^2+\lambda$\\
5 & $13\lambda^3+8\lambda^2+\lambda$\\
6 & $41\lambda^4+43\lambda^3+13\lambda^2+\lambda$\\
7 & $131\lambda^5+199\lambda^4+101\lambda^3+19\lambda^2+\lambda$\\
\hline
\end{tabular}
\bigskip
\caption{The polynomials $R_j$ in \eqref{eq:dj-bound}. The leading
coefficient is $C_{j-1}-1$, where $C_n$ is the $n$th Catalan
number.}
\label{tab:order-polynomials}
\end{table}

For $j=3$, \eqref{eq:dj-bound} reads
$\|d_3\|_X\leq\kappa\lambda\mu^2\|L_1\phi\|_X^3$; with
$\kappa=1+\lambda$, this is the leading term of
\eqref{eq:comparison} with $\widetilde\eta$ replaced by $L_1\phi$.
By \eqref{eq:tree-polynomial-identity}, the leading coefficient of
$R_j(\lambda)$ is the number of binary trees with $j$ leaves other
than the left comb, $C_{j-1}-1$. Since $\lambda$ is large in
practice, this term dominates, and
\begin{equation*}
 \|d_j\|_X\lesssim\kappa\,(C_{j-1}-1)\,\theta^{j-2}\tau\,
 \|L_1\phi\|_X .
\end{equation*}
Since $C_{j-1}$ grows like $4^{j-1}$, the leading terms of the
bounds decrease with $j$ when $\theta<1/4$, and the largest bound is
then at low order.

Now let $\varepsilon>0$ be prescribed. By \eqref{eq:dj-bound}, the
two series agree to within $\varepsilon$ at order $j$, that is,
$\|d_j\|_X\leq\varepsilon$, provided
$\kappa\mu^{j-1}\|L_1\phi\|_X^jR_j(\lambda)\leq\varepsilon$. Without
cancellation, $\kappa=1+\lambda$, and this is a condition on the
size of the data. For a fixed incident field, $\kappa=\delta$, and
the condition becomes
\begin{equation}
 \delta\leq\frac{\varepsilon}
 {\mu^{j-1}\|L_1\phi\|_X^j\,R_j(\nu\|L_1\|)} .
 \label{eq:delta-condition}
\end{equation}
At $j=3$ it reads
$\delta\leq\varepsilon/(\nu\|L_1\|\mu^2\|L_1\phi\|_X^3)$. Approximate
cancellation therefore improves the bound at every order by the
factor $\delta/(1+\nu\|L_1\|)$, since
Proposition~\ref{prop:fixed-source} improves
Theorem~\ref{thm:comparison}. The factor has a simple
interpretation: a tree in $\mathcal S_j$ and its split partner
contribute $\lambda^{v(T)}(1+\lambda)$ to the general bound, and
approximate cancellation replaces $1+\lambda$ by $\delta$.

Summing over $j$ gives a bound on the difference between the sums
in terms of the data alone. A tree with more than one leaf consists
of a root and an ordered list of at least two subtrees. With each
vertex weighted by $\lambda$, this decomposition shows that
$P(t)=\sum_{j\geq1}P_j(\lambda)t^j$ satisfies
$P=t+\lambda P^2/(1-P)$, so that
\begin{equation*}
 P(t)=\frac{1+t-\sqrt{(1+t)^2-4(1+\lambda)t}}{2(1+\lambda)} .
\end{equation*}
For $\lambda=1$, this is the generating function of the numbers
$|\mathcal T_j|=1,1,3,11,45,\ldots$. The series converges for
$|t|<t_\lambda=(\sqrt{1+\lambda}-\sqrt\lambda)^2$, and
$\lambda t_\lambda\leq1/4$. By \eqref{eq:tree-polynomial-identity},
$$\sum_{j\geq3}R_j(\lambda)t^j=\bigl(P(t)-t/(1-\lambda t)\bigr)/(1+\lambda).$$
Suppose that $\tau<t_\lambda$ and that \eqref{eq:kappa-defect} holds
for all $m\geq3$. Then
$\sum_j\|L_j(\phi,\ldots,\phi)\|_X\leq P(\tau)/\mu$ by
\eqref{eq:coefficient-tree-bound}, and thus the IBS converges absolutely,
and $\theta=\lambda\tau<1$, and it follows that  the RIBS converges. Summing
\eqref{eq:dj-bound} gives
\begin{equation}
 \|\widetilde\eta-\eta_R\|_X
 \leq\frac{\kappa}{\mu(1+\lambda)}
 \left(P(\tau)-\frac{\tau}{1-\theta}\right).
 \label{eq:summed-order-bound}
\end{equation}
Its leading term is $\kappa\lambda\mu^2\|L_1\phi\|_X^3$, in
agreement with \eqref{eq:comparison} and
\eqref{eq:fixed-source-comparison}.

The bounds of this subsection, like those of
Theorem~\ref{thm:comparison}, are conservative; in the example of
Section~\ref{sec:numerics-cubic}, the observed cubic coefficients are
smaller than the bound by about nine orders of magnitude. In
computations, the differences $d_j$ are best obtained by computing
the coefficients of both series. The bounds show how the difference
depends on the order, on the size of the data and on the
cancellation error.

\section{Numerical algorithms}
\label{sec:algorithms}

In this section we present the details of our numerical algorithms,
including both the forward and the inverse solvers. For simplicity, all computations will be performed in two dimensions.

\subsection{Forward solver}
\label{sec:forward-solver}
Following standard procedures \cite{vandenBergKleinman1997}, we
introduce the auxiliary field
\[
 \sigma(x,{\hat\vartheta})=k^2\eta(x)u(x,{\hat\vartheta}).
\]
By \eqref{eq:scattering-integral}, the scattered field can then be
represented as the convolution
\begin{equation}
 u_s(x,{\hat\vartheta})=\int_{B_a}G_k(x-y)\sigma(y,{\hat\vartheta})\,dy.
 \label{eq:contrast-source}
\end{equation}
Since $\eta$ is supported in $B_a$, $\sigma$ has the same
support. Substituting \eqref{eq:contrast-source} into the definition
of $\sigma$ yields the Lippmann-Schwinger equation in the form
\begin{equation}
 \sigma(x,{\hat\vartheta})-k^2\eta(x)\int_{B_a}G_k(x-y)\sigma(y,{\hat\vartheta})\,dy
 =k^2\eta(x)e^{ik{\hat\vartheta}\cdot x}.
 \label{eq:ls-ball}
\end{equation}
Once $\sigma$ is obtained, the scattered field is evaluated via
\eqref{eq:contrast-source}, and by \eqref{eq:scattering-amplitude}
the scattering amplitude is
$\phi(\widehat x,{\hat\vartheta})=\gamma_2(k)\int_{B_a}
e^{-ik\widehat x\cdot y}\sigma(y,{\hat\vartheta})\,dy$.

Since $\eta$ is compactly supported, we restrict computations to the
box $\Omega=[-P/2,P/2)^2$ containing $B_a$ and discretize it by a
uniform Cartesian grid of $n\times n$ points with spacing $h=P/n$.
Let $\{x_p\}$ be the grid points, let $\mathcal I_a=\{p:|x_p|\leq a\}$
index the points in $B_a$, and denote $\sigma_p=\sigma(x_p,{\hat\vartheta})$
and $\eta_p=\eta(x_p)$. Since $\sigma_p=0$ outside $B_a$,
discretization of \eqref{eq:ls-ball} leads to the linear system
\begin{equation}
 \sigma_p-k^2\eta_p\sum_{q\in\mathcal I_a}g_{p-q}\,\sigma_q
 =k^2\eta_p\,e^{ik{\hat\vartheta}\cdot x_p},
 \quad p\in\mathcal I_a,
 \label{eq:discrete-ls}
\end{equation}
and the trapezoidal rule gives the scattering amplitude
\begin{equation}
 \phi(\widehat x,{\hat\vartheta})
 =\gamma_2(k)h^2\sum_{p\in\mathcal I_a}e^{-ik\widehat x\cdot x_p}
 \sigma_p.
 \label{eq:discrete-farfield}
\end{equation}
In \eqref{eq:discrete-ls}, the weight $g_{p-q}$ plays the role of
$h^2G_k(x_p-x_q)$. Since $G_k$ is singular at the origin, the weights
are computed from the Fourier transform of the kernel truncated to a
disk of radius $R>2a$, which does not change \eqref{eq:ls-ball} and
is a smooth function \cite{VicoGreengardFerrando2016}. The details 
are given in Appendix~\ref{app:reference}.

The discrete integral operator in \eqref{eq:discrete-ls} has a
convolution structure, and the associated matrix is block circulant
with circulant blocks. Therefore, matrix-vector products can be
evaluated efficiently using FFT-based convolution. The linear system
\eqref{eq:discrete-ls} is then solved using GMRES for each incident
direction, with restart length $200$, relative residual tolerance
$10^{-12}$, and the Born approximation
$k^2\eta_pe^{ik{\hat\vartheta}\cdot x_p}$ as the initial guess.

\subsection{Inverse solver}
\label{sec:inverse-solver}

\subsubsection{Evaluation of the operators $K_m$}
Recall that the operator $K_m$ is defined by
\eqref{eq:scattering-born}. On the grid, we write
\[
 (\mathcal Gf)_p=k^2\sum_{q\in\mathcal I_a}g_{p-q}f_q,
 \quad
 (\mathcal Ff)(\widehat x,{\hat\vartheta})
 =\gamma_2(k)k^2h^2\sum_{p\in\mathcal I_a}
 e^{-ik\widehat x\cdot x_p}f_p({\hat\vartheta})
\]
for the convolution, so that $u=u^{(0)}+\mathcal G(\eta u)$
and $\phi=\mathcal F(\eta u)$, where
$u^{(0)}_p({\hat\vartheta})=e^{ik{\hat\vartheta}\cdot x_p}$. The operator $K_m$ is evaluated from the incident
end outward,
\begin{equation}
 s^{(m)}=\eta_m\,u^{(0)},\quad
 s^{(r)}=\eta_r\,\mathcal Gs^{(r+1)},\quad r=m-1,\ldots,1,
 \label{eq:discrete-born}
\end{equation}
and $K_m(\eta_1,\ldots,\eta_m)=\mathcal Fs^{(1)}$. Each application of
$K_m$ therefore requires $m-1$ convolutions per incident direction.

We write $\eta_R^{(j)}=L_j^R(\phi,\ldots,\phi)$ for the terms of the
RIBS. In \eqref{eq:ribs-rec}, the second
argument of $K_2$ is always $\eta_R^{(1)}=L_1\phi$. By
\eqref{eq:discrete-born} with $m=2$,
\begin{equation*}
 K_2(v,L_1\phi)=\mathcal F\bigl(v\,u^{(1)}\bigr),
 \qquad
 u^{(1)}=\mathcal G\bigl(\eta_R^{(1)}u^{(0)}\bigr),
\end{equation*}
where $u^{(1)}$ is the field scattered once by $L_1\phi$. This field is
computed once, and the terms of the RIBS satisfy
\begin{equation}
 \eta_R^{(j)}=-L_1\mathcal F\bigl(\eta_R^{(j-1)}u^{(1)}\bigr),
 \quad j\geq2.
 \label{eq:discrete-ribs}
\end{equation}
After the single convolution that gives $u^{(1)}$, each update requires
one product, one far-field transform and one application of
$L_1$. The cost of the first $N$ terms therefore grows linearly with
$N$, and $A$ is never formed as a matrix. The cubic term
$\mathcal D_3(L_1\phi,L_1\phi,L_1\phi)$  is
computed with \eqref{eq:discrete-born} as
$L_1K_2\bigl(L_1\phi,L_1K_2(L_1\phi,L_1\phi)\bigr)
-L_1K_3(L_1\phi,L_1\phi,L_1\phi)$.

The sum of the IBS is needed only for the comparison in
Section~\ref{sec:numerics-cubic}. There we evaluate the recurrence
\eqref{eq:ibs-rec} directly, applying each ordered composition by
\eqref{eq:discrete-born}. Since the coefficient of degree $j$
contains $\binom{j-1}{m-1}$ compositions with $K_m$, this requires
$\sum_{j=2}^{N}(j-1)2^{j-2}=(N-2)2^{N-1}+1$ convolutions per incident
direction for the first $N$ coefficients, which is feasible for
the small contrasts and the few terms used there.

\subsubsection{Regularized linear inverse}
Replacing $\sigma_p$ in \eqref{eq:discrete-farfield} by its Born
approximation $k^2\eta_pe^{ik{\hat\vartheta}\cdot x_p}$ gives the discrete
first forward operator
\begin{equation}
 (K_1\eta)(\widehat x_i,{\hat\vartheta}_l)
 =\gamma_2(k)k^2h^2\sum_{p\in\mathcal I_a}
 e^{ik({\hat\vartheta}_l-\widehat x_i)\cdot x_p}\,\eta_p.
 \label{eq:discrete-K1}
\end{equation}
We assemble it as a dense matrix whose rows are indexed by the
direction pairs $(\widehat x_i,{\hat\vartheta}_l)$ and whose columns are
indexed by $\mathcal I_a$, and compute its singular value
decomposition $K_1=\sum_is_iu_iv_i^*$, $s_1\geq s_2\geq\cdots$. We
then use the Tikhonov regularized inverse
\begin{equation}
 L_1=\sum_i\frac{s_i}{s_i^2+\alpha}\,v_iu_i^*,
 \quad \alpha=(\varepsilon s_1)^2.
 \label{eq:tikhonov}
\end{equation}
The filter factor $s_i^2/(s_i^2+\alpha)$ equals $1/2$ at
$s_i=\varepsilon s_1$, and thus $\varepsilon$ is the relative singular
value below which the data are damped. On the grid of
Section~\ref{sec:numerics}, $K_1$ has $4\,096$ rows and $2\,817$
columns, and its decomposition takes about one minute on a two-core
machine. The singular values decay slowly up to an index of a few
hundred and rapidly beyond: $s_{200}=0.28\,s_1$ and
$s_{400}=1.3\times10^{-3}s_1$, and $272$ and $313$ singular values
exceed $0.1\,s_1$ and $0.03\,s_1$, respectively. These numbers are
comparable with $(ka)^2=225$, the approximate number of degrees of
freedom of a function supported in $B_a$ whose Fourier transform is
known in the disk of radius $2k$, which is the set sampled by $K_1$.
The matrix of $L_1$ is computed once for each grid and value of
$\varepsilon$ and stored, and thus each application of $L_1$ is one
matrix--vector product. The projection
$L_1K_1=\sum_i s_i^2(s_i^2+\alpha)^{-1}v_iv_i^*$ is formed from the
same decomposition, and operator norms between the discrete supremum
norms are computed as maximum absolute value row sums of the corresponding
matrices.

\subsubsection{Reconstruction procedure}
\label{sec:comparison-algorithms}

In practice, data are generated by the forward
solver of Section~\ref{sec:forward-solver} or by the methods of
Appendix~\ref{app:reference}
The RIBS involves the linear operator
$Av=L_1K_2(v,L_1\phi)$ of \eqref{eq:T}. By \eqref{eq:reduced-term},
its terms are $L_j^R(\phi,\ldots,\phi)=(-A)^{j-1}L_1\phi$, and so the
RIBS is the Neumann series for $(I+A)^{-1}L_1\phi$. On the grid,
$K_2(v,L_1\phi)=\mathcal F(v\,u^{(1)})$, where
$u^{(1)}=\mathcal G(L_1\phi\,u^{(0)})$, and therefore
\begin{equation*}
 Av=L_1\mathcal F\bigl(v\,u^{(1)}\bigr).
\end{equation*}
Each application of $A$ costs one update
of \eqref{eq:discrete-ribs}. That is, a pointwise product, a far-field
transform and an application of $L_1$.

Since the RIBS is a Neumann series, it converges for generic data if
and only if the spectral radius $\rho(A)$ is less than one, and its
terms then decay like $\rho(A)^j$. The condition $\theta<1$ of
Theorem~\ref{thm:ribs} is sufficient, since
$\rho(A)\leq\|A\|\leq\theta$. Similarly, the forward Born series is
the Neumann series for $(I-Q)^{-1}u^{(0)}$, where
\begin{equation}
Q(x)=k^2\int_{B_a}G_k(x-y)\eta(y)u(y)\,dy,
 \quad x\in B_a,
 \label{eq:volume-operator}
\end{equation}
 and its
convergence is governed in the same way by $\rho(Q)$. We compute
both spectral radii by the implicitly restarted Arnoldi method with
tolerance $10^{-8}$, using only matrix--vector products, and obtain
convergence thresholds by linear interpolation of the spectral radii
on a grid of contrasts. When $\rho(A)<1$, the sum of the RIBS is
approximated by the partial sum of $200$ terms.

When $\rho(A)\geq1$, the RIBS diverges, but if $I+A$ is invertible,
the right-hand side of \eqref{eq:resolvent}, $(I+A)^{-1}L_1\phi$,
still defines a reconstruction. We compute it by GMRES with restart
length $300$ and relative tolerance $10^{-12}$, applying $A$ as above
at each iteration.

The complete procedure is summarized below.
\begin{itemize}
\item \textbf{Algorithm: reduced inverse Born series}
 \begin{enumerate}
 \item[(1)] Measure the scattering amplitude
 $\phi(\widehat x_i,{\hat\vartheta}_l)$.
 \item[(2)] Assemble $K_1$ by \eqref{eq:discrete-K1}, compute its
 singular value decomposition, and form $L_1$ by
 \eqref{eq:tikhonov}.
 \item[(3)] Set $\eta_R^{(1)}=L_1\phi$ and compute the stored
 field $u^{(1)}=\mathcal G(\eta_R^{(1)}u^{(0)})$.
 \item[(4)] For $j=2,\ldots,N$, compute $\eta_R^{(j)}$ by
 \eqref{eq:discrete-ribs}, and return
 $\eta_{R,N}=\sum_{j=1}^N\eta_R^{(j)}$.
 \item[(5)] Alternatively, solve $(I+A)\eta_R=L_1\phi$ by
 GMRES, applying $A v=L_1\mathcal F(v\,u^{(1)})$ at each
 iteration. This gives the sum of the series when
 $\rho(A)<1$ and remains defined beyond its radius.
 \end{enumerate}
\end{itemize}

\section{Numerical simulations}
\label{sec:numerics}

In this section, we present numerical results obtained with the
algorithms of Section~\ref{sec:algorithms}. The computational domain
is $\Omega=[-6.4,6.4)^2$, with a $128\times128$ grid and mesh size
$h=0.1$. The coefficient is supported in $B_a$ with $a=3$, which
contains $2\,817$ grid points. The wavenumber is $k=5$, so that
$ka=15$, the wavelength is $1.26$, and there are about $12.6$ grid
points per wavelength. We use $64$ incident directions and $64$
observation directions, equally spaced on the unit circle; the data
therefore consist of $4\,096$ complex amplitudes. In order to avoid
an inverse crime, data that are computed with the forward solver
are generated on a grid of half the spacing ($256\times256$
points).

We write $\eta=Jp$, where the profile $p$ satisfies
$\|p\|_{L^\infty}=1$, so that $J=\|\eta\|_{L^\infty}$ is the contrast. We
consider three profiles. Let
$S(t)=e^{-1/t}/(e^{-1/t}+e^{-1/(1-t)})$ for $0<t<1$, with $S=0$ for
$t\leq0$ and $S=1$ for $t\geq1$, and let
$b(x;c,r)=\exp\bigl(1-r^2/(r^2-|x-c|^2)\bigr)$ for $|x-c|<r$ and
$b(x;c,r)=0$ otherwise.
\begin{enumerate}
\item[(A)] \emph{Smooth disk:} $p(x)=1-S(|x|-1.5)$, so that $p=1$
 for $|x|\leq1.5$ and $p=0$ for $|x|\geq2.5$. The data are computed from the reference solution
 \eqref{eq:partial-wave-amplitude}, \eqref{eq:radial-coefficients}
 with $r_1=1.5$ and $r_2=2.5$ (Appendix~\ref{app:reference}).
\item[(B)] \emph{Two inhomogeneities:}
 $p(x)=b\bigl(x;(-0.8,0.7),1.3\bigr)
 +0.7\,b\bigl(x;(1.0,-0.9),1.0\bigr)$. The data are computed by the
 forward solver on the finer grid.
\item[(C)] \emph{Sharp disk:} the indicator function of the disk of
 radius $1.6$ centered at $c=(0.3,-0.2)$. The value at each grid
 point is the fraction of the surrounding cell covered by the disk.
 The data are computed from
 \eqref{eq:partial-wave-amplitude}, \eqref{eq:disk-coefficients}
 with $R_0=1.6$, translated to $c$.
\end{enumerate}

The relative errors reported in the tables are computed as
\begin{equation*}
 \frac{\|\eta_N-\eta\|_2}{\|\eta\|_2},
\end{equation*}
where $\eta_N$ is the sum of the first $N$ terms of the RIBS and the
norm is the discrete $L^2$ norm over $B_a$. As a baseline we also
compute the projection $L_1K_1\eta$ and its error. This is the
reconstruction obtained by applying $L_1$ to the linearized data,
and $(I-L_1K_1)\eta$ is the regularization error that appears in
\eqref{eq:absolute}. The limit of the RIBS is computed as in
Section~\ref{sec:comparison-algorithms}. Unless stated otherwise,
the regularization parameter is $\varepsilon=0.03$. The discrete
norms of $K_1$ and of $V$ with $\eta=1$ are $62.82$ and
$48.24$, close to $\nu=63.06$ and $\mu=48.37$ from
\eqref{eq:scattering-2d}. Table~\ref{tab:constants} lists the
constants that enter the estimates.

\begin{table}[t]
\centering
\begin{tabular}{lrlr}
\hline
$\mu$ & $48.37$ & $\nu$ & $63.06$\\
$\|L_1\|$ & $44.1$ & $\nu\|L_1\|$ & $2\,781$\\
Right side of \eqref{eq:reduced-condition} & $7.43\times10^{-6}$ &
$\|L_1\phi\|_{L^\infty}$ bound in \eqref{eq:quarter-condition} &
$1.86\times10^{-6}$\\
Bound on $\|\eta\|_{L^\infty}$ in \eqref{eq:ribs-error-condition} &
$3.72\times10^{-6}$ & $1/\mu$ & $0.0207$\\
Cubic coefficient in \eqref{eq:absolute} & $2.41\times10^{10}$ &
$\mu^2\nu\|L_1\|(1+\nu\|L_1\|)$ & $1.81\times10^{10}$\\
\hline
\end{tabular}
\vspace{10pt}
\caption{Constants of the estimates for $k=5$, $a=3$ and the
Tikhonov inverse \eqref{eq:tikhonov} with $\varepsilon=0.03$. The
last entry is the numerator coefficient in \eqref{eq:comparison}.}
\label{tab:constants}
\end{table}

None of the data below satisfy the sufficient conditions of
Theorems~\ref{thm:ribs}--\ref{thm:comparison}: at $J=0.04$, for
example, $\theta=\mu\nu\|L_1\|\,\|L_1\phi\|_{L^\infty}$ is about
$5.3\times10^3$ (Table~\ref{tab:num-chain}). Most also violate
$\mu\|\eta\|_{L^\infty}<1$. The forward problem, however, is solved
directly, and its Born series converges at every contrast for which
we computed its rate (Section~\ref{sec:numerics-domains}). The
numerical experiments thus test whether the estimates
are valid outside the regime where they are proved.

\subsection{Reconstructions}
\label{sec:numerics-reconstructions}

In Figures~\ref{fig:recon-A-low} and \ref{fig:recon-A-high}, we
present reconstructions of the low- and high-contrast smooth disk,
with $J=0.04$ and $J=0.12$, respectively. In
Figures~\ref{fig:recon-B-low} and \ref{fig:recon-B-high}, we present
reconstructions of the low- and high-contrast inhomogeneities, with
$J=0.04$ and $J=0.2$. Figure~\ref{fig:recon-C} shows the sharp disk
with $J=0.04$. Each figure shows the coefficient, the projection,
the first term $L_1\phi$, and the sum of the first five terms (low
contrast) or nine terms (high contrast) of the RIBS, together with a
cross section along the anti-diagonal. The relative errors are
reported in Tables~\ref{tab:recon-A-low}--\ref{tab:recon-C}. The
figures show the real parts of the reconstructed coefficients; the imaginary parts are generally small. 

At low contrast, the reduced series converges rapidly. For the two
inhomogeneities (Figure~\ref{fig:recon-B-low}), $\rho(A)=0.12$, and the
partial sums reach the error of the projection, $0.0349$, within
three terms. The nonlinear terms thus remove the linearization
error, and what remains is the regularization error. For the sharp
disk (Figure~\ref{fig:recon-C}) this error is large: the relative
error of the reduced sum is $0.141$, and its supremum error is
0.32$J$, close to $\|(I-L_1K_1)\eta\|_{L^\infty}=0.33J$. In both
cases the error of the limit differs from that of the projection by
less than $1\%$. For the smooth disk (Figure~\ref{fig:recon-A-low}),
the limit has the larger error $0.0135$, against $0.0084$ for the
projection and $0.0083$ for the sum of the IBS. This is the
reduction error estimated in Theorem~\ref{thm:comparison}; for this
coefficient its cubic coefficient is about five times that for the
inhomogeneities (Section~\ref{sec:numerics-cubic}).

At high contrast, the reduction error can exceed the regularization
error. For the inhomogeneities at $J=0.2$ (Figure~\ref{fig:recon-B-high}),
the RIBS converges at the rate $\rho(A)=0.57$. Its error after
five terms is $0.068$, but its limit has error $0.075$, about twice
that of the projection. For the smooth disk at $J=0.12$
(Figure~\ref{fig:recon-A-high}), the RIBS still converges, at the
rate $0.90$, to a reconstruction with error $0.124$, fifteen times
the error of the projection.

\begin{figure}[tbp]
\centering
\subfloat[Reconstruction of $\eta$ using the RIBS]{\includegraphics[width=0.96\textwidth]{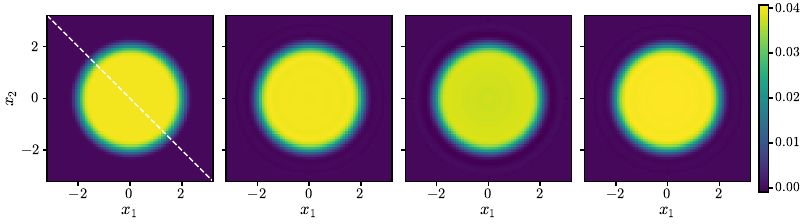}}\\[-3pt]
\subfloat[Anti-diagonal cross section]{\includegraphics[width=0.56\textwidth]{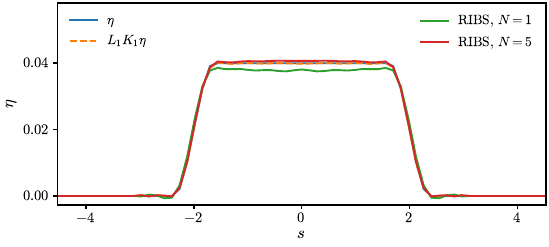}}
\caption{Reconstructions of the low-contrast smooth disk ($J=0.04$).
In (a), from left to right: $\eta$, the projection $L_1K_1\eta$,
the first term $L_1\phi$, and the sum of the first five terms of
the RIBS; (b) is the cross section along the dashed line
$x_2=-x_1$, with $s$ the signed distance from the origin.}
\label{fig:recon-A-low}
\par\vspace{6pt}
{\small
\begin{tabular}{ccccccc}
\hline
Projection & $N=1$ & $N=2$ & $N=3$ & $N=4$ & $N=5$ & Limit\\
\hline
0.0084 & 0.1914 & 0.0490 & 0.0189 & 0.0128 & 0.0133 & 0.0135\\
\hline
\end{tabular}}
\captionof{table}{Relative reconstruction errors of the RIBS
corresponding to Figure~\ref{fig:recon-A-low}, after $N$ terms. The
sum of the IBS has error $0.0083$.}
\label{tab:recon-A-low}
\end{figure}

\begin{figure}[tbp]
\centering
\subfloat[Reconstruction of $\eta$ using the RIBS]{\includegraphics[width=\textwidth]{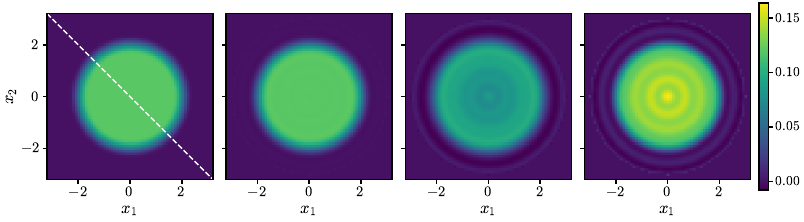}}\\[-1pt]
\subfloat[Anti-diagonal cross section]{\includegraphics[width=0.56\textwidth]{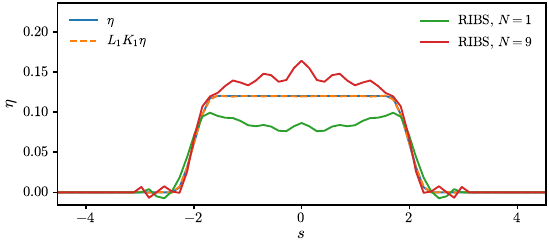}}
\caption{Reconstructions of the high-contrast smooth disk
($J=0.12$). Panels as in Figure~\ref{fig:recon-A-low}, with the sum
of the first nine terms.}
\label{fig:recon-A-high}
\par\vspace{6pt}
{\small
\begin{tabular}{ccccccc}
\hline
Projection & $N=1$ & $N=3$ & $N=5$ & $N=7$ & $N=9$ & Limit\\
\hline
0.0084 & 0.5485 & 0.3350 & 0.1611 & 0.1445 & 0.1525 & 0.1238\\
\hline
\end{tabular}}
\captionof{table}{Relative reconstruction errors of the RIBS
corresponding to Figure~\ref{fig:recon-A-high}, after $N$ terms.}
\label{tab:recon-A-high}
\end{figure}

\begin{figure}[tbp]
\centering
\subfloat[Reconstruction of $\eta$ using the RIBS]{\includegraphics[width=\textwidth]{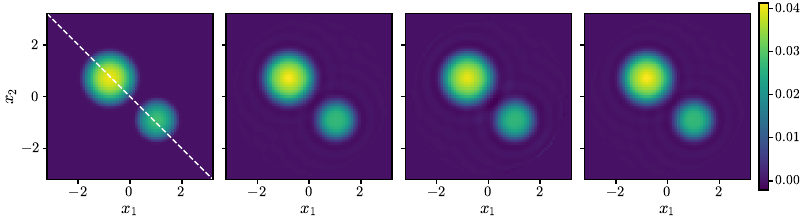}}\\[-1pt]
\subfloat[Anti-diagonal cross section]{\includegraphics[width=0.56\textwidth]{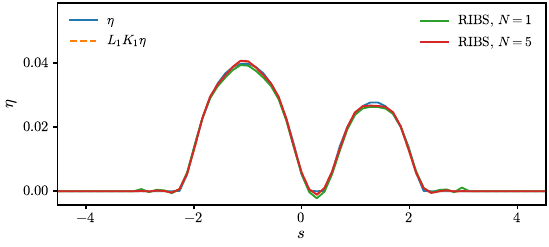}}
\caption{Reconstructions of the low-contrast inhomogeneities ($J=0.04$).
Panels as in Figure~\ref{fig:recon-A-low}, with the sum of the
first five terms.}
\label{fig:recon-B-low}
\par\vspace{6pt}
{\small
\begin{tabular}{ccccccc}
\hline
Projection & $N=1$ & $N=2$ & $N=3$ & $N=4$ & $N=5$ & Limit\\
\hline
0.0349 & 0.0974 & 0.0355 & 0.0347 & 0.0347 & 0.0347 & 0.0347\\
\hline
\end{tabular}}
\captionof{table}{Relative reconstruction errors of the RIBS
corresponding to Figure~\ref{fig:recon-B-low}, after $N$ terms. The
sum of the IBS has error $0.0348$.}
\label{tab:recon-B-low}
\end{figure}

\begin{figure}[tbp]
\centering
\subfloat[Reconstruction of $\eta$ using the RIBS]{\includegraphics[width=\textwidth]{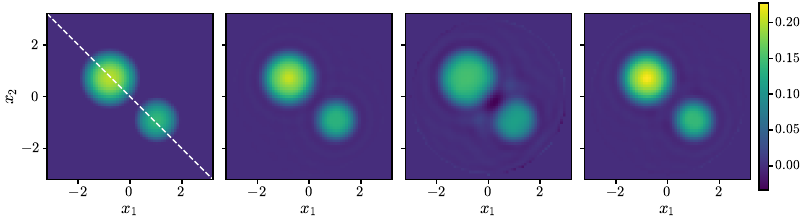}}\\[-1pt]
\subfloat[Anti-diagonal cross section]{\includegraphics[width=0.56\textwidth]{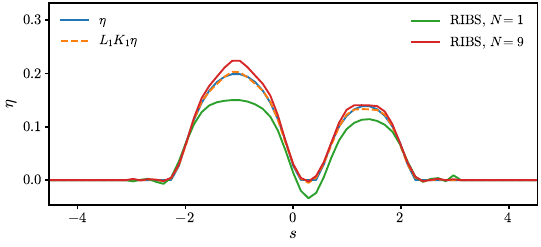}}
\caption{Reconstructions of the high-contrast inhomogeneities ($J=0.2$).
Panels as in Figure~\ref{fig:recon-A-low}, with the sum of the
first nine terms.}
\label{fig:recon-B-high}
\par\vspace{6pt}
{\small
\begin{tabular}{ccccccc}
\hline
Projection & $N=1$ & $N=3$ & $N=5$ & $N=7$ & $N=9$ & Limit\\
\hline
0.0349 & 0.4364 & 0.1709 & 0.0680 & 0.0746 & 0.0758 & 0.0751\\
\hline
\end{tabular}}
\captionof{table}{Relative reconstruction errors of the RIBS
corresponding to Figure~\ref{fig:recon-B-high}, after $N$ terms.}
\label{tab:recon-B-high}
\end{figure}

\begin{figure}[tbp]
\centering
\subfloat[Reconstruction of $\eta$ using the RIBS]{\includegraphics[width=\textwidth]{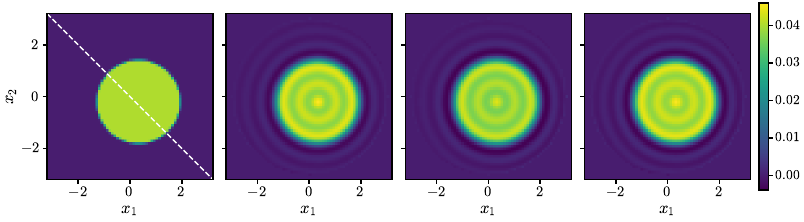}}\\[-1pt]
\subfloat[Anti-diagonal cross section]{\includegraphics[width=0.56\textwidth]{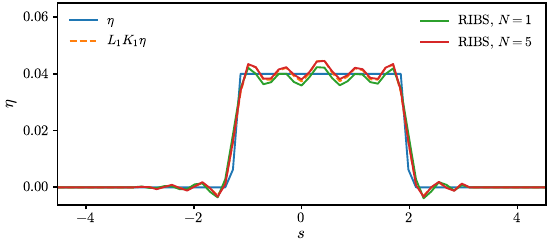}}
\caption{Reconstructions of the sharp disk ($J=0.04$). Panels as in
Figure~\ref{fig:recon-A-low}, with the sum of the first five
terms.}
\label{fig:recon-C}
\par\vspace{6pt}
{\small
\begin{tabular}{ccccccc}
\hline
Projection & $N=1$ & $N=2$ & $N=3$ & $N=4$ & $N=5$ & Limit\\
\hline
0.1419 & 0.2153 & 0.1465 & 0.1414 & 0.1413 & 0.1414 & 0.1414\\
\hline
\end{tabular}}
\captionof{table}{Relative reconstruction errors of the RIBS
corresponding to Figure~\ref{fig:recon-C}, after $N$ terms. The sum
of the IBS has error $0.1413$.}
\label{tab:recon-C}
\end{figure}

\subsection{Order of the reduction error}
\label{sec:numerics-cubic}

The first two coefficients of the IBS and the RIBS agree, and
$\widetilde\eta-\eta_R=\mathcal D_3(L_1\phi,L_1\phi,L_1\phi)$. To test this, we computed both sums for
the smooth disk and the two inhomogeneities with $J$ varying from $0.0025$ to
$0.04$. The IBS was evaluated directly from \eqref{eq:ibs-rec}, as
described in Section~\ref{sec:inverse-solver}, and summed to $10$
terms, or $13$ for the smooth disk at $J=0.04$; the last terms are
below $1.3\times10^{-7}$ in the supremum norm. The RIBS was summed to $40$
terms. The quantity $\mathcal D_3(L_1\phi,L_1\phi,L_1\phi)$ is
computed from the ordered Born operators as
$L_1K_2(L_1\phi,L_1K_2(L_1\phi,L_1\phi))-L_1K_3(L_1\phi,L_1\phi,L_1\phi)$.
Figure~\ref{fig:num-sweep} and Table~\ref{tab:num-sweep} show the
results.

The norm of $\widetilde\eta-\eta_R$ grows with slope $2.99$ for
(A) and $3.00$ for (B) on logarithmic scales. At $J=0.0025$, it
agrees with $\|\mathcal D_3(L_1\phi,L_1\phi,L_1\phi)\|_{L^\infty}$ to
within $0.6\%$ for (A) and $0.1\%$ for (B), and the remainder
$\widetilde\eta-\eta_R-\mathcal D_3(L_1\phi,L_1\phi,L_1\phi)$ grows
by a factor of about $16$ when $J$ is doubled. The cubic term is nonzero
even for the radial coefficient (A). The cancellation identities of
Proposition~\ref{prop:cancellation} therefore fail for these full
angular data, consistent with Section~\ref{sec:fixed-source}. The ratio
$\|\mathcal D_3(L_1\phi,L_1\phi,L_1\phi)\|_{L^\infty}
/\|L_1\phi\|_{L^\infty}^3$ is $13.9$ for (A) and $2.6$ for (B), whereas
the coefficient in \eqref{eq:absolute} is $2.41\times10^{10}$ and
 $\mu^2\nu\|L_1\|(1+\nu\|L_1\|)$ in
\eqref{eq:comparison} is $1.81\times10^{10}$.

The figure also shows the distances of the linear and reduced
reconstructions from the projection $L_1K_1\eta$. The linear
reconstruction differs from it by the linearization error, which is
of second order in $J$. By \eqref{eq:absolute-identity}, the
distance of the reduced sum from $L_1K_1\eta$ contains, in
addition, the cubic term $\mathcal D(\eta)$. For (A) this term
dominates: the distance grows with slope $2.85$, and for
$J\geq0.005$ it consists mostly of the reduction error
$\widetilde\eta-\eta_R$.

\begin{figure}[t]
\centering
\includegraphics[width=\textwidth]{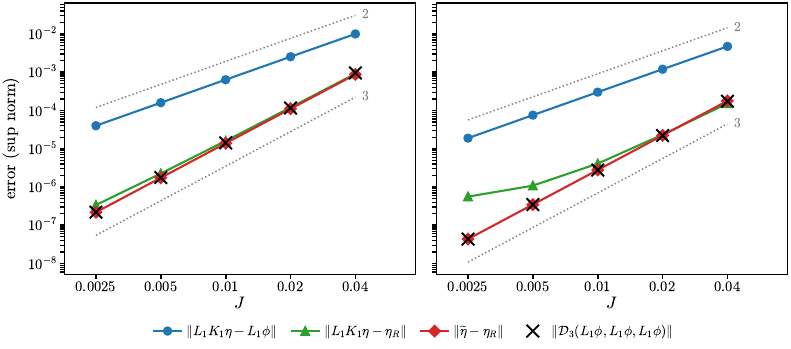}
\caption{Smooth disk (left) and inhomogeneities (right) at small
contrast. Supremum-norm distances of $L_1\phi$ and of the reduced
sum $\eta_R$ from $L_1K_1\eta$; the difference
$\widetilde\eta-\eta_R$ between the sum of the IBS and the reduced
sum; and the cubic term $\mathcal D_3(L_1\phi,L_1\phi,L_1\phi)$. The IBS is summed directly to $10$ terms ($13$
for the smooth disk at $J=0.04$) and the RIBS to $40$. The dotted
lines have slopes $2$ and $3$.}
\label{fig:num-sweep}
\end{figure}

\begin{table}[t]
\centering
\small
\begin{tabular}{llcccc}
\hline
Case & $J$ & $\|L_1K_1\eta-L_1\phi\|$ & $\|L_1K_1\eta-\eta_R\|$ &
$\|\widetilde\eta-\eta_R\|$ & $\|\mathcal D_3\|$\\
\hline
Smooth disk & $0.0025$ & $4.01\times10^{-5}$ & $3.38\times10^{-7}$ & $2.19\times10^{-7}$ & $2.20\times10^{-7}$\\
 & $0.005$ & $1.60\times10^{-4}$ & $2.25\times10^{-6}$ & $1.75\times10^{-6}$ & $1.77\times10^{-6}$\\
 & $0.01$ & $6.40\times10^{-4}$ & $1.61\times10^{-5}$ & $1.39\times10^{-5}$ & $1.43\times10^{-5}$\\
 & $0.02$ & $2.55\times10^{-3}$ & $1.20\times10^{-4}$ & $1.11\times10^{-4}$ & $1.16\times10^{-4}$\\
 & $0.04$ & $1.01\times10^{-2}$ & $9.19\times10^{-4}$ & $8.78\times10^{-4}$ & $9.62\times10^{-4}$\\
 & slope & $1.99$ & $2.85$ & $2.99$ & $3.02$\\[2pt]
Two inhomogeneities & $0.0025$ & $1.90\times10^{-5}$ & $5.60\times10^{-7}$ & $4.36\times10^{-8}$ & $4.36\times10^{-8}$\\
 & $0.005$ & $7.59\times10^{-5}$ & $1.09\times10^{-6}$ & $3.49\times10^{-7}$ & $3.48\times10^{-7}$\\
 & $0.01$ & $3.03\times10^{-4}$ & $4.09\times10^{-6}$ & $2.79\times10^{-6}$ & $2.78\times10^{-6}$\\
 & $0.02$ & $1.20\times10^{-3}$ & $2.34\times10^{-5}$ & $2.23\times10^{-5}$ & $2.21\times10^{-5}$\\
 & $0.04$ & $4.75\times10^{-3}$ & $1.54\times10^{-4}$ & $1.79\times10^{-4}$ & $1.75\times10^{-4}$\\
 & slope & $1.99$ & $2.06$ & $3.00$ & $2.99$\\
\hline
\end{tabular}
\vspace{10pt}
\caption{Data of Figure~\ref{fig:num-sweep} (supremum norms). Here
$\|\mathcal D_3\|$ denotes
$\|\mathcal D_3(L_1\phi,L_1\phi,L_1\phi)\|_{L^\infty}$; slopes are
least-squares fits in $\log J$.}
\label{tab:num-sweep}
\end{table}

\subsection{Convergence domain}
\label{sec:numerics-domains}

Figure~\ref{fig:num-rates} shows the asymptotic rates of the RIBS
and of the forward Born series as functions of $J$ for the smooth
disk and the two inhomogeneities. For the RIBS, the rate is $\rho(A)$, by
\eqref{eq:reduced-term}, and for the forward Born series it is
$\rho(V)$. Table~\ref{tab:num-thresholds} lists the contrasts
at which the rate of the RIBS reaches one, obtained by linear
interpolation. For the smooth disk, the RIBS diverges for
$J>0.136$, where $\|L_1\phi\|_{L^\infty}=0.125$, about $1.7\times10^4$
times the right side of \eqref{eq:reduced-condition}; for the two
inhomogeneities, the threshold is $J=0.395$, where the ratio is
$4.0\times10^4$. The sufficient radius is thus an underestimate. The forward Born series converges for all the
coefficients shown; for (A) at $J=0.25$ its rate is $0.72$,
although $\mu\|\eta\|_{L^\infty}=12.1$.

\begin{figure}[t]
\centering
\includegraphics[width=\textwidth]{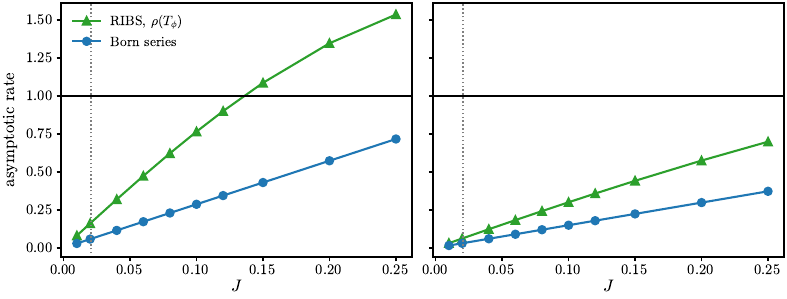}
\caption{Asymptotic rates per term against $J$ for the smooth
disk (left) and the inhomogeneities (right): the RIBS, given by
$\rho(A)$, and the forward Born series, given by
$\rho(V)$. A series converges when its rate is less than
one. The dotted vertical line marks $J=1/\mu$. Condition
\eqref{eq:reduced-condition} holds only for $\|L_1\phi\|_{L^\infty}$
below $7.4\times10^{-6}$, far to the left of every point shown.}
\label{fig:num-rates}
\end{figure}

\begin{table}[t]
\centering
\begin{tabular}{lccc}
\hline
Case & $J$ & $\|L_1\phi\|_{L^\infty}$ & ratio\\
\hline
Smooth disk & $0.136$ & $0.125$ & $1.7\times10^{4}$\\
Two inhomogeneities & $0.395$ & $0.299$ & $4.0\times10^{4}$\\
\hline
\end{tabular}
\vspace{10pt}
\caption{Observed convergence thresholds of the RIBS
($\varepsilon=0.03$). The ratio is $\|L_1\phi\|_{L^\infty}$ at the
threshold divided by the sufficient radius
\eqref{eq:reduced-condition}.}
\label{tab:num-thresholds}
\end{table}

To locate the loss in the sufficient condition,
Table~\ref{tab:num-chain} lists each quantity in the inequalities
\begin{equation*}
 \rho(A)\leq\|A\|
 \leq\|L_1\|\,\|K_2(\cdot,L_1\phi)\|
 \leq\mu\nu\|L_1\|\,\|L_1\phi\|_{L^\infty}
\end{equation*}
used in the proof of Theorem~\ref{thm:ribs}, together with  $\rho(V)\leq\|V\|\leq\mu\|\eta\|_{L^\infty}$ for the
forward series. The bound
$\|K_2(\cdot,L_1\phi)\|\leq\nu\mu\|L_1\phi\|_{L^\infty}$ is off by a factor
of about $15$ for (A) and $40$ for (B). Separating $L_1$ from $K_2$
loses a further factor between $126$ and $132$ for (A) and about
$100$ for (B); this is the largest single loss. The norm of
$A$ exceeds its spectral radius by a factor between $9$ and
$11$. In particular, $\|A\|>1$ at $J=0.04$, and thus the criterion
$\|A\|<1$ also fails, although
the reduced series converges. The ratios barely depend on $J$. The
losses in the forward chain are smaller: $\mu\|\eta\|_{L^\infty}$
exceeds $\|V\|$ by $1.8$ for (A) and $6.1$ for (B), and
$\|V\|$ exceeds $\rho(V)$ by $9.2$ and $5.3$.

\begin{table}[t]
\centering
\small
\setlength{\tabcolsep}{4pt}
\begin{tabular}{llcccc|ccc}
\hline
Case & $J$ & $\mu\nu\|L_1\|\|L_1\phi\|_{L^\infty}$ &
$\|L_1\|\|K_2(\cdot,L_1\phi)\|$ & $\|A\|$ & $\rho(A)$ &
$\mu\|\eta\|_{L^\infty}$ & $\|V\|$ & $\rho(V)$\\
\hline
Smooth disk & $0.01$ & $1.34\times10^{3}$ & $91.7$ & $0.697$ &
$0.0805$ & $0.48$ & $0.26$ & $0.029$\\
 & $0.04$ & $5.27\times10^{3}$ & $363$ & $2.80$ & $0.319$ &
$1.93$ & $1.05$ & $0.115$\\
 & $0.1$ & $1.27\times10^{4}$ & $875$ & $6.94$ & $0.764$ &
$4.84$ & $2.63$ & $0.286$\\[2pt]
Two inhomogeneities & $0.01$ & $1.37\times10^{3}$ & $32.5$ & $0.326$ &
$0.0308$ & $0.48$ & $0.079$ & $0.015$\\
 & $0.04$ & $5.39\times10^{3}$ & $129$ & $1.30$ & $0.122$ &
$1.93$ & $0.32$ & $0.060$\\
 & $0.1$ & $1.29\times10^{4}$ & $316$ & $3.24$ & $0.300$ &
$4.84$ & $0.79$ & $0.149$\\
\hline
\end{tabular}
\vspace{10pt}
\caption{Quantities in the bounds for the reduced series (left)
and the forward Born series (right), in supremum norms,
with $\varepsilon=0.03$.}
\label{tab:num-chain}
\end{table}

\begin{remark}\label{rem:composite-constant}
The proofs of Theorems~\ref{thm:ribs}-\ref{thm:comparison}
and Lemma~\ref{lem:defect} use the product $\nu\|L_1\|$ only through
the bounds $\|L_1K_m\|\leq\nu\|L_1\|\mu^{m-1}$, $m\geq1$. The
convergence and error estimates therefore remain valid with
$\nu\|L_1\|$ replaced throughout by any constant
$\widetilde\nu$ such that
\begin{equation}
 \|L_1K_m\|\leq\widetilde\nu\mu^{m-1},\quad m\geq1,
 \label{eq:composite-constant}
\end{equation}
while \eqref{eq:born-bound} is still used for the forward series.
In the present example, $\|L_1K_1\|=6.47$, compared to
$\nu\|L_1\|=2\,781$. We obtain the lower bounds
$\|L_1K_2\|/\mu\geq1.84$ and $\|L_1K_3\|/\mu^2\geq0.36$. We
have not computed the smallest admissible $\widetilde\nu$, but
these values indicate that \eqref{eq:composite-constant} can
improve the constants substantially.
\end{remark}

Table~\ref{tab:num-reg} repeats these measurements for the regularization parameter $\varepsilon$
between $0.01$ and $0.2$. The thresholds were located on grids of
$J$ with steps $0.02$ for (A) and $0.04$ for (B), using
$\rho(A)$. Over this range of $\varepsilon$, $\nu\|L_1\|$
decreases, and the right side of \eqref{eq:reduced-condition}
increases, by a factor of about $20$, and the coefficient in
\eqref{eq:absolute}, which grows like $(\nu\|L_1\|)^2$, changes by a
factor of more than $400$. The observed thresholds and cubic
coefficients change much less: for (A), $\|L_1\phi\|_{L^\infty}$ at the
threshold stays between $0.125$ and $0.180$. Much of the size of
$\nu\|L_1\|$ is due to the supremum norms; its $L^2$ counterpart,
$\|K_1\|_2\|L_1\|_2=1/(2\varepsilon)$, is $16.7$ for
$\varepsilon=0.03$. The accuracy of the reduced sum also depends on
$\varepsilon$. For the smooth disk at $J=0.04$, its limit has twice
the error of the projection for $\varepsilon=0.01$ and a slightly
smaller one for $\varepsilon\geq0.1$, where the reduction error
partly offsets the regularization error.

\begin{table}[t]
\centering
\small
\setlength{\tabcolsep}{3.5pt}
\begin{tabular}{lrccccccc}
\hline
 & & & \multicolumn{2}{c}{Threshold in $J$} &
\multicolumn{2}{c}{Cubic coeff.} &
\multicolumn{2}{c}{Errors, (A), $J=0.04$}\\
$\varepsilon$ & $\nu\|L_1\|$ &
\eqref{eq:reduced-condition} & (A) & (B) & (A) & (B) & Proj. &
RIBS\\
\hline
$0.01$ & $7\,416$ & $2.79\times10^{-6}$ & $0.130$ & $0.387$ &
$14.8$ & $2.91$ & $0.0075$ & $0.0151$\\
$0.02$ & $4\,042$ & $5.11\times10^{-6}$ & $0.133$ & $0.390$ &
$14.3$ & $2.72$ & $0.0078$ & $0.0142$\\
$0.03$ & $2\,781$ & $7.43\times10^{-6}$ & $0.136$ & $0.395$ &
$13.9$ & $2.57$ & $0.0084$ & $0.0135$\\
$0.05$ & $1\,696$ & $1.22\times10^{-5}$ & $0.141$ & $0.410$ &
$13.3$ & $2.40$ & $0.0113$ & $0.0126$\\
$0.1$ & $821$ & $2.52\times10^{-5}$ & $0.161$ & $>0.48$ &
$11.8$ & $2.00$ & $0.0316$ & $0.0270$\\
$0.2$ & $356$ & $5.80\times10^{-5}$ & $0.258$ & $>0.48$ &
$9.32$ & $1.13$ & $0.1051$ & $0.1017$\\
\hline
\end{tabular}
\caption{Dependence on the regularization parameter. The third
column is the right side of \eqref{eq:reduced-condition}, and the
thresholds are those of the RIBS; ${>}0.48$ means that no threshold
was found for $J\leq0.48$. The cubic coefficient is
$\|\mathcal D_3(L_1\phi,L_1\phi,L_1\phi)\|_{L^\infty}/\|L_1\phi\|_{L^\infty}^3$
at small $J$. The last two columns are relative $L^2$ errors of the
projection and of the limit of the RIBS, computed from $60$ terms.}
\label{tab:num-reg}
\end{table}

\subsection{Beyond the radius of the reduced series}
\label{sec:numerics-beyond}

When $I+A$ is invertible, the right side of
\eqref{eq:resolvent} defines a reconstruction even if
$\rho(A)\geq1$ and the reduced series diverges. We computed it
by step (5) of the algorithm in
Section~\ref{sec:comparison-algorithms} for $J$ up to $0.3$ for (A)
and $0.5$ for (B); GMRES reached a relative residual below
$10^{-12}$ in $11$ to $72$ iterations. Figure~\ref{fig:num-resum}
and Table~\ref{tab:num-resum} compare its error with that of
$L_1\phi$. Below the threshold $\rho(A)=1$, which occurs at
$J\approx0.136$ for (A) and $J\approx0.395$ for (B), it coincides
with the sum of the reduced series. Beyond the threshold it remains
more accurate than the linear reconstruction over a range of
contrasts. For (A) its error is $0.25$ at $J=0.16$ and $0.46$ at
$J=0.2$, against $0.71$ and $0.85$ for $L_1\phi$. For (B) it is
$0.35$ at $J=0.4$ and $0.69$ at $J=0.5$, against $0.80$ and $0.94$.
For (A), the advantage is lost at $J=0.25$, where both errors are
about $1$.

\begin{figure}[t]
\centering
\includegraphics[width=\textwidth]{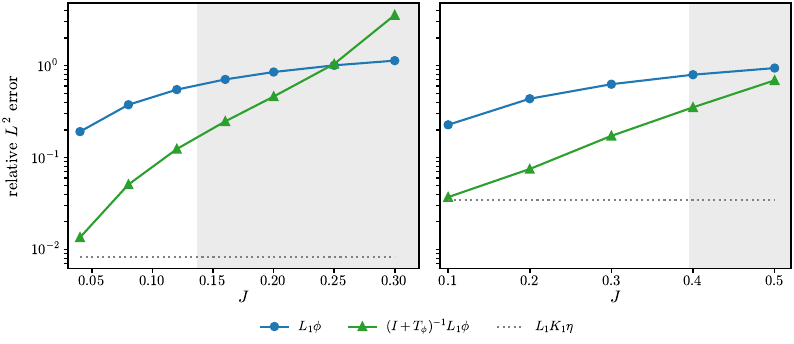}
\caption{Relative $L^2$ errors against $J$ for the smooth disk
(left) and the inhomogeneities (right): the linear reconstruction
$L_1\phi$ and $(I+A)^{-1}L_1\phi$ computed by GMRES. The
dotted line is the error of the projection $L_1K_1\eta$. In the
shaded region $\rho(A)\geq1$, and the reduced series
diverges.}
\label{fig:num-resum}
\end{figure}

\begin{table}[t]
\centering
\begin{tabular}{llcccc}
\hline
Case & $J$ & $\rho(A)$ & $L_1\phi$ &
$(I+A)^{-1}L_1\phi$ & GMRES \\
\hline
Smooth disk & $0.04$ & $0.319$ & $0.1914$ & $0.0135$ & $11$\\
 & $0.08$ & $0.622$ & $0.3753$ & $0.0509$ & $15$\\
 & $0.12$ & $0.900$ & $0.5485$ & $0.1238$ & $19$\\
 & $0.16$ & $1.143$ & $0.7081$ & $0.2475$ & $24$\\
 & $0.2$ & $1.346$ & $0.8519$ & $0.4611$ & $30$\\
 & $0.25$ & $1.535$ & $1.0070$ & $1.0428$ & $43$\\
 & $0.3$ & $1.648$ & $1.1330$ & $3.5478$ & $72$\\[2pt]
Two inhomogeneities & $0.1$ & $0.300$ & $0.2270$ & $0.0371$ & $12$\\
 & $0.2$ & $0.574$ & $0.4364$ & $0.0751$ & $16$\\
 & $0.3$ & $0.813$ & $0.6277$ & $0.1721$ & $21$\\
 & $0.4$ & $1.009$ & $0.7966$ & $0.3516$ & $26$\\
 & $0.5$ & $1.161$ & $0.9405$ & $0.6913$ & $33$\\
\hline
\end{tabular}
\caption{The reduced sum beyond its radius: relative $L^2$ errors
of $L_1\phi$ and of $(I+A)^{-1}L_1\phi$, with the number of
GMRES iterations. The errors of the projection are $0.0084$ (A) and
$0.0349$ (B). The iteration count of GMRES is indicated.}
\label{tab:num-resum}
\end{table}

\subsection{Noise}
\label{sec:numerics-noise}

To test the sensitivity to noise, we added complex Gaussian noise
to the data for the inhomogeneities at $J=0.02$, scaled so that its
supremum is $\delta\|\phi\|_{L^\infty}$, and used the same $L_1$.
Table~\ref{tab:num-noise} lists the results. For $\delta\leq10^{-3}$
the error of the reduced sum remains $0.035$. It increases to
$0.038$ for $\delta=10^{-2}$ and to $0.056$ for
$\delta=3\times10^{-2}$, still below the error $0.072$ of
$L_1\phi$.

\begin{table}[t]
\centering
\begin{tabular}{ccc}
\hline
Noise level $\delta$ & $L_1\phi$ & RIBS\\
\hline
$0$ & $0.0574$ & $0.0348$\\
$10^{-4}$ & $0.0574$ & $0.0348$\\
$10^{-3}$ & $0.0574$ & $0.0348$\\
$10^{-2}$ & $0.0592$ & $0.0378$\\
$3\times10^{-2}$ & $0.0722$ & $0.0563$\\
\hline
\end{tabular}
\caption{Relative $L^2$ errors with noisy data (inhomogeneities,
$J=0.02$, $\varepsilon=0.03$). The RIBS is summed to $40$ terms.}
\label{tab:num-noise}
\end{table}

\section{Discussion}
\label{sec:discussion}

In this paper we have studied the convergence and approximation error of the RIBS. The
RIBS is obtained from the IBS by retaining a single term at each order. We have shown that
the RIBS converges if $\|L_1\phi\|_X$ is sufficiently small, and that
its error is controlled by the error of the regularized linear inverse
together with a term that is cubic in the coefficient. We have also
compared the RIBS with the IBS. The two series agree to second order,
and their sums differ by a term of cubic order unless the omitted
terms cancel. For a fixed incident field, the cancellation holds when
$L_1$ accurately reconstructs the intermediate coefficients that arise
from multiple scattering. For full angular data, the cancellation does
not hold. The numerical simulations confirm these results and show
that, at low contrast, the accuracy of the RIBS is comparable to that
of the IBS.

Several directions for further research are apparent. The estimates
obtained here are conservative. In particular, the RIBS converges for
data far outside the region guaranteed by Theorem~\ref{thm:ribs}, and
it would be of interest to obtain sharper bounds. In addition, methods
to resum the IBS beyond its radius of convergence could be potentially valuable. The extension of our numerical results to three
dimensions and to other inverse problems, such as optical tomography
could be pursued. Finally, applications to machine learning of the RIBS can be envisioned \cite{SchotlandTitiWang2026}.

\section*{Acknowledgements}
John Schotland was partially supported by the Simons Foundation grant SFI-MPS-TSRG-00023182-04. He is grateful to Academia Sinica for their hospitality and support. Jenn-Nan Wang was partially supported by NSTC grant 115-2123-M-002-013.

Generative AI (Claude and ChatGPT) was used to assist with the development and
verification of mathematical arguments, drafting and revision of the text, and preparation of the figures. It was also used for code development and numerical computations. The authors take full responsibility for the results of this study and the final form of the manuscript.

\section*{Data availability statement}
The codes used to perform the numerical simulations are available from the authors upon reasonable request.

\appendix

\section{Details and validation of the forward solver}
\label{app:reference}

The weights in \eqref{eq:discrete-ls} are obtained as follows. For
$x,y\in B_a$ we have $|x-y|\leq2a$, and thus the kernel in
\eqref{eq:ls-ball} may be replaced by its truncation $G_k\chi_{B_R}$
to the disk of radius $R$ \cite{VicoGreengardFerrando2016}, and we take
$R=2a+0.2$. Integrating in
polar coordinates gives
\begin{equation}
 \widehat{G_k\chi_{B_R}}(\xi)
 =\frac{1+\frac{i\pi R}{2}
 \bigl(|\xi|J_1(|\xi|R)H_0^{(1)}(kR)
 -kJ_0(|\xi|R)H_1^{(1)}(kR)\bigr)}{|\xi|^2-k^2},
 \label{eq:truncated-kernel}
\end{equation}
a smooth function of $\xi$ whose singularity at $|\xi|=k$ is
removable. The weights are
\begin{equation}
 g_p=\frac{1}{n^2}\sum_{m}\widehat{G_k\chi_{B_R}}(\xi_m)\,
 e^{i\xi_m\cdot hp},\quad \xi_m=\frac{2\pi m}{P},
 \label{eq:discrete-convolution}
\end{equation}
where $m$ and $p$ range over $\{-n/2,\ldots,n/2-1\}^2$ and indices are
taken modulo $n$. The sum in \eqref{eq:discrete-ls} is then the
convolution of the truncated kernel with the trigonometric
interpolant of $\sigma$, evaluated at $x_p$. Because $P>2a+R$, the
periodic images of $B_a$ lie at distance greater than $R$ from $B_a$,
and thus the periodization introduces no error in $B_a$, and the scheme is
spectrally accurate for smooth coefficients.

For radial coefficients the scattering amplitude can be computed
independently of the grid. We use these reference amplitudes to
generate the data for the smooth and sharp disks of
Section~\ref{sec:numerics} and to validate the solver of
Section~\ref{sec:forward-solver}. Expanding the incident wave as
$e^{ik{\hat\vartheta}\cdot x}=\sum_mi^mJ_m(kr)e^{im(\varphi-\varphi_{\hat\vartheta})}$,
where $x=r(\cos\varphi,\sin\varphi)$ and
$\theta=(\cos\varphi_{\hat\vartheta},\sin\varphi_{\hat\vartheta})$, the scattered field
outside the support is
$u_s=\sum_mi^m\beta_mH_m^{(1)}(kr)e^{im(\varphi-\varphi_{\hat\vartheta})}$. The
large-argument form of $H_m^{(1)}$ and \eqref{eq:amplitude-definition}
give
\begin{equation}
 \phi(\widehat x,{\hat\vartheta})
 =\sqrt{\frac{2}{\pi k}}\,e^{-i\pi/4}
 \sum_{m}\beta_m\,e^{im(\varphi_{\widehat x}-\varphi_{\hat\vartheta})},
 \label{eq:partial-wave-amplitude}
\end{equation}
which we truncate at $|m|\leq45$; the coefficients satisfy
$\beta_{-m}=\beta_m$. Let $k_J=k\sqrt{1+J}$ be the wavenumber in a
medium with $\eta=J$. For a homogeneous disk of radius $R_0$ with
$\eta=J$, continuity of the field and its normal derivative at
$r=R_0$ gives
\begin{equation}
 \beta_m=\frac{kJ_m'(kR_0)J_m(k_JR_0)-k_JJ_m(kR_0)J_m'(k_JR_0)}
 {k_JH_m^{(1)}(kR_0)J_m'(k_JR_0)-kH_m^{(1)\prime}(kR_0)J_m(k_JR_0)}.
 \label{eq:disk-coefficients}
\end{equation}
A disk centered at $c$ is handled by multiplying
\eqref{eq:partial-wave-amplitude} by $e^{ik({\hat\vartheta}-\widehat x)\cdot c}$.
For a coefficient that equals $J$ for $r\leq r_1$, varies smoothly
for $r_1<r<r_2$ and vanishes for $r\geq r_2$, the radial function
$f_m$ is equal to $J_m(k_Jr)$ for $r\leq r_1$ and is obtained for
$r_1<r<r_2$ by integrating
\begin{equation*}
 f''+\frac1rf'+\Bigl(k^2\bigl(1+\eta(r)\bigr)-\frac{m^2}{r^2}\Bigr)f=0
\end{equation*}
with an eighth-order Runge-Kutta method (relative tolerance
$10^{-13}$). Matching $f_m$ and $f_m'$ to
$J_m(kr)+\beta_mH_m^{(1)}(kr)$ at $r=r_2$ gives
\begin{equation}
 \beta_m=\frac{J_m(kr_2)f_m'(r_2)-kJ_m'(kr_2)f_m(r_2)}
 {kH_m^{(1)\prime}(kr_2)f_m(r_2)-H_m^{(1)}(kr_2)f_m'(r_2)}.
 \label{eq:radial-coefficients}
\end{equation}

The solver agrees with these reference amplitudes as follows. For
the smooth disk of Section~\ref{sec:numerics}, the maximum
difference, relative to the maximum of the amplitude, is
$2.0\times10^{-4}$, $1.7\times10^{-6}$ and $4.9\times10^{-9}$ for
$h=0.2$, $0.1$ and $0.05$ at $J=0.05$, and $2.1\times10^{-4}$,
$2.0\times10^{-6}$ and $5.0\times10^{-9}$ at $J=0.2$. For the
sharp disk it is $1.4\times10^{-3}$, $3.5\times10^{-4}$ and
$1.1\times10^{-4}$ for $h=0.1$, $0.05$ and $0.025$. The reciprocity
relation $\phi(\widehat x,{\hat\vartheta})=\phi(-{\hat\vartheta},-\widehat x)$ holds to
$1.4\times10^{-13}$.
For the smooth disk, GMRES requires on average $10$ iterations per
incident direction at $J=0.05$ and $21$ at $J=0.2$, for each of the
three grids; on the grid of Section~\ref{sec:numerics}, the $64$
solves take $0.8$\,s and $1.6$\,s on a two-core machine.


\begin{thebibliography}{99}

\bibitem{MarkelOSullivanSchotland2003}
Markel V A, O'Sullivan J A and Schotland J C 2003
Inverse problem in optical diffusion tomography. IV. Nonlinear inversion
formulas
\emph{J. Opt. Soc. Am. A} \textbf{20} 903--912
\url{https://doi.org/10.1364/JOSAA.20.000903}

\bibitem{MoskowSchotland2008}
Moskow S and Schotland J C 2008
Convergence and stability of the inverse scattering series for diffuse
waves
\emph{Inverse Problems} \textbf{24} 065005
\url{https://doi.org/10.1088/0266-5611/24/6/065005}

\bibitem{MoskowSchotland2009}
Moskow S and Schotland J C 2009
Numerical studies of the inverse Born series for diffuse waves
\emph{Inverse Problems} \textbf{25} 095007
\url{https://doi.org/10.1088/0266-5611/25/9/095007}

\bibitem{PanasyukEtAl2006}
Panasyuk G Y, Markel V A, Carney P S and Schotland J C 2006
Nonlinear inverse scattering and three-dimensional near-field optical
imaging
\emph{Appl. Phys. Lett.} \textbf{89} 221116
\url{https://doi.org/10.1063/1.2396921}

\bibitem{MachidaSchotland2015}
Machida M and Schotland J C 2015
Inverse Born series for the radiative transport equation
\emph{Inverse Problems} \textbf{31} 095009
\url{https://doi.org/10.1088/0266-5611/31/9/095009}

\bibitem{ArridgeMoskowSchotland2012}
Arridge S, Moskow S and Schotland J C 2012
Inverse Born series for the Calderon problem
\emph{Inverse Problems} \textbf{28} 035003
\url{https://doi.org/10.1088/0266-5611/28/3/035003}

\bibitem{AbhishekBonnetMoskow2020}
Abhishek A, Bonnet M and Moskow S 2020
Modified forward and inverse Born series for the Calderon and diffuse-wave
problems
\emph{Inverse Problems} \textbf{36} 114001
\url{https://doi.org/10.1088/1361-6420/abae11}

\bibitem{GardeHyvonen2022}
Garde H and Hyv\"onen N 2022
Series reversion in Calder\'on's problem
\emph{Math. Comp.} \textbf{91} 1925--1953
\url{https://doi.org/10.1090/mcom/3729}

\bibitem{GardeHyvonenKuutela2023}
Garde H, Hyv\"onen N and Kuutela T 2023
Series reversion for electrical impedance tomography with modeling
errors
\emph{Inverse Problems} \textbf{39} 085007
\url{https://doi.org/10.1088/1361-6420/acdab8}

\bibitem{WegleinEtAl2003}
Weglein A B, Ara\'ujo F V, Carvalho P M, Stolt R H, Matson K H, Coates R T,
Corrigan D, Foster D J, Shaw S A and Zhang H 2003
Inverse scattering series and seismic exploration
\emph{Inverse Problems} \textbf{19} R27--R83
\url{https://doi.org/10.1088/0266-5611/19/6/201}

\bibitem{KilgoreMoskowSchotland2012}
Kilgore K, Moskow S and Schotland J C 2012
Inverse Born series for scalar waves
\emph{J. Comput. Math.} \textbf{30} 601--614
\url{https://doi.org/10.4208/jcm.1205-m3935}

\bibitem{CakoniMengZhou2025}
Cakoni F, Meng S and Zhou Z 2025
On the recovery of two function-valued coefficients in the Helmholtz
equation for inverse scattering problems via inverse Born series
\emph{Inverse Problems} \textbf{41} 075004
\url{https://doi.org/10.1088/1361-6420/ade621}

\bibitem{KilgoreMoskowSchotland2017}
Kilgore K, Moskow S and Schotland J C 2017
Convergence of the Born and inverse Born series for electromagnetic
scattering
\emph{Appl. Anal.} \textbf{96} 1737--1748
\url{https://doi.org/10.1080/00036811.2017.1292349}

\bibitem{BardsleyGuevaraVasquez2014}
Bardsley P and Guevara Vasquez F 2014
Restarted inverse Born series for the Schr\"odinger problem with discrete
internal measurements
\emph{Inverse Problems} \textbf{30} 045014
\url{https://doi.org/10.1088/0266-5611/30/4/045014}

\bibitem{JostKohn1952}
Jost R and Kohn W 1952
Construction of a potential from a phase shift
\emph{Phys. Rev.} \textbf{87} 977
\url{https://doi.org/10.1103/PhysRev.87.977}

\bibitem{Moses1956}
Moses H E 1956
Calculation of the scattering potential from reflection coefficients
\emph{Phys. Rev.} \textbf{102} 559
\url{https://doi.org/10.1103/PhysRev.102.559}

\bibitem{Prosser1969}
Prosser R T 1969
Formal solutions of inverse scattering problems
\emph{J. Math. Phys.} \textbf{10} 1819--1822
\url{https://doi.org/10.1063/1.1664766}

\bibitem{DevaneyWolf1982}
Devaney A J and Wolf E 1982
A new perturbation expansion for inverse scattering from
three-dimensional finite-range potentials
\emph{Phys. Lett. A} \textbf{89} 269--272
\url{https://doi.org/10.1016/0375-9601(82)90850-7}

\bibitem{HoskinsSchotland2022}
Hoskins J G and Schotland J C 2022
Analysis of the inverse Born series: an approach through geometric
function theory
\emph{Inverse Problems} \textbf{38} 074001
\url{https://doi.org/10.1088/1361-6420/ac661f}

\bibitem{MahankaliYang2023}
Mahankali S and Yang Y 2023
Norm-dependent convergence and stability of the inverse scattering series
for diffuse and scalar waves
\emph{Inverse Problems} \textbf{39} 054005
\url{https://doi.org/10.1088/1361-6420/acc682}

\bibitem{Louis1996}
Louis A K 1996
Approximate inverse for linear and some nonlinear problems
\emph{Inverse Problems} \textbf{12} 175--190
\url{https://doi.org/10.1088/0266-5611/12/2/005}

\bibitem{Snieder1998}
Snieder R 1998
The role of nonlinearity in inverse problems
\emph{Inverse Problems} \textbf{14} 387--404
\url{https://doi.org/10.1088/0266-5611/14/3/003}

\bibitem{MoskowSchotland2019}
Moskow S and Schotland J C 2019
Inverse Born series
\emph{in The Radon Transform: The First 100 Years and Beyond}
(Radon Series on Computational and Applied Mathematics vol~22)
ed R Ramlau and O Scherzer
(Berlin/Boston: De Gruyter) pp~273--295
\url{https://doi.org/10.1515/9783110560855-012}

\bibitem{MarkelSchotland2022}
Markel V A and Schotland J C 2022
Reduced inverse Born series: a computational study
\emph{J. Opt. Soc. Am. A} \textbf{39} C179--C189
\url{https://doi.org/10.1364/JOSAA.473683}

\bibitem{DLMF}
National Institute of Standards and Technology
\emph{NIST Digital Library of Mathematical Functions}
Ch.~10, Bessel functions
\url{https://dlmf.nist.gov/10}
(accessed 1 December 2026)

\bibitem{vandenBergKleinman1997}
van den Berg P M and Kleinman R E 1997
A contrast source inversion method
\emph{Inverse Problems} \textbf{13} 1607--1620
\url{https://doi.org/10.1088/0266-5611/13/6/013}

\bibitem{VicoGreengardFerrando2016}
Vico F, Greengard L and Ferrando M 2016
Fast convolution with free-space Green's functions
\emph{J. Comput. Phys.} \textbf{323} 191--203
\url{https://doi.org/10.1016/j.jcp.2016.07.028}

\bibitem{SchotlandTitiWang2026}
Schotland J C, Titi A and Wang J-N 2026
Inverse Born series based neural operators
\emph{Preprint} arXiv:2608.18262
\url{https://arxiv.org/abs/2608.18262}

\end{thebibliography}
\end{document}